%% file: main.tex
\pdfoutput=1
\documentclass[11pt]{article}
\usepackage[letterpaper,textwidth=126.53mm,textheight=193.31mm,centering]{geometry}
\usepackage{amsmath,amssymb,amsthm,graphicx}
\usepackage{tikz}
\usetikzlibrary{arrows.meta,calc}
\usepackage{flafter}
\usepackage{microtype}
\usepackage[numbers]{natbib}
\usepackage{xurl}
\usepackage[colorlinks=true,citecolor=blue,urlcolor=blue,linkcolor=blue]{hyperref}
\input{definitions}

\title{Collatz survivor histories\\ as a random walk with a wall}
\author{Siddharth Sharma\\[2pt]\small\href{mailto:ssharma6@terpmail.umd.edu}{\texttt{ssharma6@terpmail.umd.edu}}}
\date{}
\hypersetup{pdftitle={Collatz survivor histories as a random walk with a wall},pdfauthor={Siddharth Sharma}}
\begin{document}
\raggedbottom
\setlength{\emergencystretch}{2.5em}
\allowdisplaybreaks[2]
\setlength{\textfloatsep}{14pt plus 3pt minus 3pt}
\setlength{\intextsep}{12pt plus 3pt minus 3pt}
\setlength{\floatsep}{12pt plus 3pt minus 3pt}
\setcounter{topnumber}{2}
\setcounter{bottomnumber}{2}
\setcounter{totalnumber}{3}
\renewcommand{\topfraction}{0.85}
\renewcommand{\bottomfraction}{0.75}
\renewcommand{\textfraction}{0.12}
\renewcommand{\floatpagefraction}{0.75}
\maketitle
\begin{abstract}\input{abstract}\end{abstract}
\noindent\textit{Keywords:} Collatz dynamics, killed random walks, exact renormalization flow, critical state, arithmetic denominators.
\input{sections/s01_intro}
\input{sections/s02_notation}
\input{sections/s03_flow}
\input{sections/s04_tilt}
\input{sections/s05_SA}
\input{sections/s06_critical}
\input{sections/s07_numerics}
\input{sections/s08_denominator}
\input{sections/s09_stability}
\input{sections/s10_integers}
\input{sections/s11_discussion}
\input{sections/s12_appendix}

\input{references}
\end{document}

%% file: definitions.tex
\theoremstyle{plain}
\newtheorem{theorem}{Theorem}[section]
\newtheorem{lemma}[theorem]{Lemma}
\newtheorem{proposition}[theorem]{Proposition}
\newtheorem{corollary}[theorem]{Corollary}
\theoremstyle{definition}
\newtheorem{definition}[theorem]{Definition}

\newtheorem{remark}[theorem]{Remark}
\newtheorem{conjecture}[theorem]{Conjecture}
\newtheorem{example}[theorem]{Example}
\newtheorem{hypothesis}[theorem]{Hypothesis}
\newcommand{\Z}{\mathbb Z}
\newcommand{\N}{\mathbb N}
\newcommand{\R}{\mathbb R}
\newcommand{\E}{\mathbb E}

\newcommand{\Om}{\Omega}

\newcommand{\dd}{\mathrm d}
\newcommand{\Prob}{\mathbb P}
\newcommand{\Ps}{\mathbb P^{*}}
\newcommand{\Es}{\mathbb E^{*}}

\newcommand{\sg}{\sigma_c}

%% file: abstract.tex
The multiplicative-survivor ensemble of the Collatz map is, exactly, the law of a random walk with geometric steps killed at the origin. This identification yields a closed theory of the ensemble. Its survival function obeys an exact one-step flow, which in Hopf--Cole variables is a lattice analogue of Polchinski's equation, and the conditioned history law is an explicit Markov chain. The zero-drift exponential tilt has normalizer $e^{F(1)}$, the pressure of Part~I, and gives $Z_r\le e^{rF(1)}$ for every $r$. The Sparre Andersen identity gives the sharp asymptotics $Z_r\simeq r^{-3/2}e^{rF(1)}\Phi(\{r\kappa\})$ with an explicit oscillating prefactor, and an explicit harmonic function of the killed walk identifies the critical state as a Bessel-$3$ Doob transform. At the critical state the reduced denominator is given by an exact identity, the translation term of the affine blocks is irrelevant, and the common divisor obeys an exact modular selection rule. Exact computation to horizon $12\,000$ and an integer sieve to $2^{34}$ confirm each prediction, and a Lean~4 companion formalizes the algebraic components.

%% file: sections/s01_intro.tex
\section{Introduction}\label{sec:intro}

This paper is about the statistical mechanics of the trajectories of the Collatz map on the positive integers. The first half of the introduction is deliberately slow: it sets up, from the definition of the map, the objects that the rest of the paper studies (valuation words, $2$-adic cylinders, partial and full affine blocks, survivors, and the ensemble they form), and it does so on a single running example. Readers who know the first paper of this series \citep{paper1} may go directly to Section~\ref{sec:results}. Background on the Collatz problem is in \citep{lagarias85,wirsching,lagariasbook} and in the annotated bibliographies \citep{lagariasbib,lagariasbib2}; for the probabilistic and statistical-mechanical language we point to \citep{durrett,lawlerlimic,spitzerbook} (random walks), \citep{goldenfeld,cardy} (renormalization group) and \citep{ruelle,bowen} (thermodynamic formalism).

\subsection{The Collatz map and its valuation words}\label{sec:words}
Let $n$ be an odd positive integer. The Collatz map sends $n$ to $3n+1$, which is even, and then halves repeatedly until an odd number is reached. Writing $a=v_2(3n+1)\ge1$ for the number of halvings, the \emph{accelerated} (odd-to-odd) map is
\[
T(n)=\frac{3n+1}{2^{a}},\qquad a=a(n)=v_2(3n+1).
\]
The integer $a(n)$ is the \emph{valuation} of the step. Following the orbit $n,T(n),T^2(n),\dots$ and recording the valuations produces the \emph{valuation word} $w=(a_1,a_2,\dots,a_r)$ of the first $r$ steps. As an example, the orbit of $n=7$ is
\[
7\xrightarrow{\ a=1\ }11\xrightarrow{\ a=1\ }17\xrightarrow{\ a=2\ }13\xrightarrow{\ a=3\ }5\xrightarrow{\ a=4\ }1,
\]
because $3\cdot7+1=22=2\cdot11$, $34=2\cdot17$, $52=4\cdot13$, $40=8\cdot5$ and $16=16\cdot1$. Its valuation word after five steps is $w=(1,1,2,3,4)$, and we write $K_j=a_1+\dots+a_j$ for the number of halvings performed in the first $j$ steps, so that $K_1,\dots,K_5=1,2,4,7,11$ and $K(w)=K_5=11$.

The point of recording $w$ is that the word determines the orbit segment by an explicit formula. One step is the affine map $x\mapsto(3x+1)/2^{a}$, and a composition of affine maps is affine. Define integers $C_j$ by $C_0=0$ and $C_{j+1}=3C_j+2^{K_j}$.

\begin{definition}[Partial and full blocks]\label{def:blocks}
Let $w=(a_1,\dots,a_r)$ be a word with $a_i\ge1$. For $0\le j\le r$ the \emph{partial block} of $w$ of length $j$ is the affine map
\[
B_{w,j}(x)=\frac{3^{j}x+C_j}{2^{K_j}},\qquad C_j=\sum_{i=1}^{j}3^{\,j-i}2^{K_{i-1}},
\]
and the \emph{full block} of $w$ is $B_w=B_{w,r}$, with constant term $C_w=C_r$. The number $3^j/2^{K_j}$ is the \emph{coefficient} of the partial block.
\end{definition}
The partial block of length $j$ is the composition of the first $j$ one-step maps, and $B_{w,j+1}=\big(x\mapsto(3x+1)/2^{a_{j+1}}\big)\circ B_{w,j}$; this is exactly the recursion $C_{j+1}=3C_j+2^{K_j}$. If the first $j$ valuations of the orbit of $n$ are $a_1,\dots,a_j$, then $T^j(n)=B_{w,j}(n)$. For $n=7$ and $w=(1,1,2,3,4)$ the data are as in Table~\ref{tab:running}: for instance $B_{w,3}(7)=(27\cdot7+19)/16=13$ and the full block gives $B_w(7)=(243\cdot7+347)/2048=1$.

\begin{table}[ht]
\centering\small
\renewcommand{\arraystretch}{1.15}
\begin{tabular}{c|ccccccc}
$j$ & $a_j$ & $K_j$ & $C_j$ & $3^j$ & $2^{K_j}$ & $T^j(7)=B_{w,j}(7)$ & $H_j=j\log3-K_j\log2$\\ \hline
$1$ & $1$ & $1$ & $1$ & $3$ & $2$ & $11$ & $+0.4055$\\
$2$ & $1$ & $2$ & $5$ & $9$ & $4$ & $17$ & $+0.8109$\\
$3$ & $2$ & $4$ & $19$ & $27$ & $16$ & $13$ & $+0.5232$\\
$4$ & $3$ & $7$ & $73$ & $81$ & $128$ & $5$ & $-0.4576$\\
$5$ & $4$ & $11$ & $347$ & $243$ & $2048$ & $1$ & $-2.1316$
\end{tabular}
\caption{The running example $n=7$: valuation word $w=(1,1,2,3,4)$, partial blocks $B_{w,j}$ for $j=1,\dots,4$ and full block $B_w=B_{w,5}$. The last column is the height of Section~\ref{sec:survivors}; it changes sign at $j=4$, where $2^{K_4}=128$ first exceeds $3^4=81$.}\label{tab:running}
\end{table}

\subsection{Two-adic cylinders and the weight \texorpdfstring{$2^{-K(w)}$}{2 to the minus K(w)}}\label{sec:cylinders}
Which odd integers have a given word $w$? The answer is a single residue class, and this is the reason why the weight $2^{-K(w)}$ will appear everywhere in the paper.

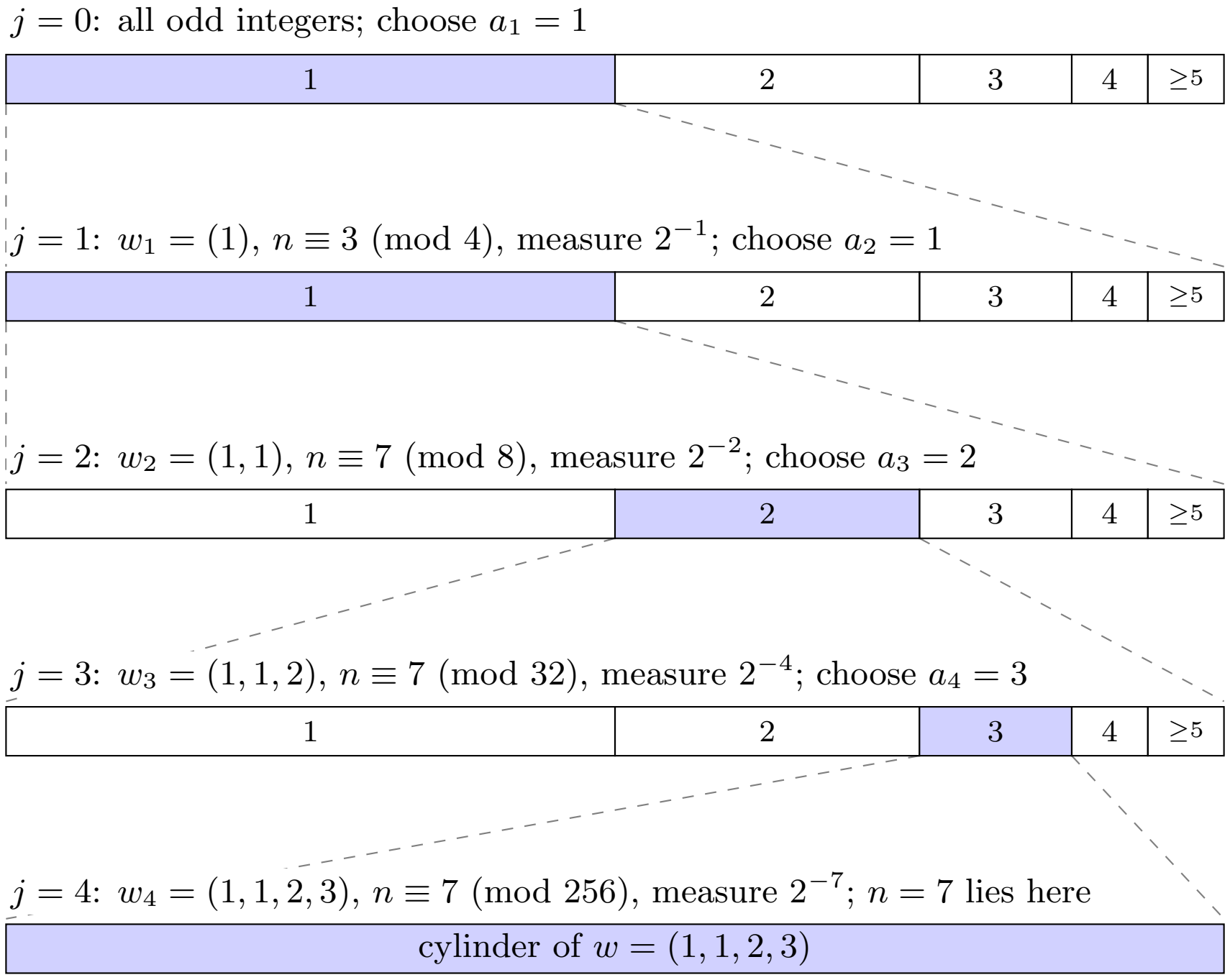
\begin{figure}[ht]
\centering
\newcommand{\cylrow}[2]{%
 \foreach \a/\xa/\xb/\lab in {1/0/0.5/{$1$},2/0.5/0.75/{$2$},3/0.75/0.875/{$3$},4/0.875/0.9375/{$4$},5/0.9375/1/{$\scriptstyle\ge5$}}{%
   \pgfmathsetmacro{\xl}{11.2*\xa}\pgfmathsetmacro{\xr}{11.2*\xb}%
   \ifnum\a=#2 \fill[blue!18] (\xl,#1) rectangle (\xr,#1+0.45);\fi
   \draw (\xl,#1) rectangle (\xr,#1+0.45);
   \node[font=\scriptsize] at ({(\xl+\xr)/2},#1+0.225) {\lab};
 }}
\begin{tikzpicture}[x=1cm,y=1cm,font=\footnotesize]
\draw[dashed,gray] (0,0) -- (0,-1.95+0.45) (5.6,0) -- (11.2,-1.95+0.45);
\draw[dashed,gray] (0,-2) -- (0,-3.95+0.45) (5.6,-2) -- (11.2,-3.95+0.45);
\draw[dashed,gray] (5.6,-4) -- (0,-5.95+0.45) (8.4,-4) -- (11.2,-5.95+0.45);
\draw[dashed,gray] (8.4,-6) -- (0,-7.95+0.45) (9.8,-6) -- (11.2,-7.95+0.45);
\cylrow{0}{1}
\cylrow{-2}{1}
\cylrow{-4}{2}
\cylrow{-6}{3}
\draw[fill=blue!18] (0,-8) rectangle (11.2,-7.55);
\node at (5.6,-7.775) {\footnotesize cylinder of $w=(1,1,2,3)$};
\node[anchor=west,fill=white,inner sep=1pt] at (0,0.75) {$j=0$: all odd integers; choose $a_1=1$};
\node[anchor=west,fill=white,inner sep=1pt] at (0,-1.25) {$j=1$: $w_1=(1)$, $n\equiv3\ (\mathrm{mod}\ 4)$, measure $2^{-1}$; choose $a_2=1$};
\node[anchor=west,fill=white,inner sep=1pt] at (0,-3.25) {$j=2$: $w_2=(1,1)$, $n\equiv7\ (\mathrm{mod}\ 8)$, measure $2^{-2}$; choose $a_3=2$};
\node[anchor=west,fill=white,inner sep=1pt] at (0,-5.25) {$j=3$: $w_3=(1,1,2)$, $n\equiv7\ (\mathrm{mod}\ 32)$, measure $2^{-4}$; choose $a_4=3$};
\node[anchor=west,fill=white,inner sep=1pt] at (0,-7.25) {$j=4$: $w_4=(1,1,2,3)$, $n\equiv7\ (\mathrm{mod}\ 256)$, measure $2^{-7}$; $n=7$ lies here};
\end{tikzpicture}
\caption{Nested $2$-adic cylinders for the valuation word of $n=7$. Each bar represents the current cylinder, redrawn at full width; it is divided into pieces according to the next valuation $a$ (a piece of valuation $a$ has relative size $2^{-a}$; the last piece collects all $a\ge5$). The shaded piece is the one containing $7$. The dashed lines indicate the magnification from one row to the next. After $j$ steps the cylinder is the residue class of $7$ modulo $2^{K_j+1}$, of measure $2^{-K_j}$.}\label{fig:cylinders}
\end{figure}

\begin{proposition}[Cylinders]\label{prop:cylinder}
Let $w=(a_1,\dots,a_r)$ be any word with $a_i\ge1$. The set $\mathcal C(w)$ of odd positive integers whose first $r$ valuations are $a_1,\dots,a_r$ is a single residue class modulo $2^{K(w)+1}$. Its density among the odd integers is $2^{-K(w)}$.
\end{proposition}
\begin{proof}
Induction on $r$. For $r=1$: $v_2(3n+1)=a$ means $3n+1\equiv2^a\pmod{2^{a+1}}$, i.e.\ $n\equiv3^{-1}(2^a-1)\pmod{2^{a+1}}$ (the inverse of $3$ exists modulo a power of $2$), and the residue is odd because $2^a-1$ is odd. This is one class modulo $2^{a_1+1}$.

Suppose $\mathcal C(a_1,\dots,a_r)=\{n\equiv c\bmod2^{K_r+1}\}$ and write $n=c+2^{K_r+1}t$ with $t\in\Z$. Then $x=T^r(n)=B_{w,r}(n)=x_0+2\cdot3^rt$ with $x_0=B_{w,r}(c)$ an odd integer. The condition $v_2(3x+1)=a_{r+1}$ says $x\equiv c'\pmod{2^{a_{r+1}+1}}$ for an odd residue $c'$, that is, $3^rt\equiv(c'-x_0)/2\pmod{2^{a_{r+1}}}$. Since $3^r$ is invertible modulo $2^{a_{r+1}}$ this fixes $t$ modulo $2^{a_{r+1}}$, so $n$ is fixed modulo $2^{K_r+1}\cdot2^{a_{r+1}}=2^{K_{r+1}+1}$. A class modulo $2^{K+1}$ has density $2^{-(K+1)}$ among all integers, hence $2^{-K}$ among the odd ones.
\end{proof}
In the language of $2$-adic analysis \citep{koblitz}, the odd $2$-adic integers carry a normalized Haar measure, and $\mathcal C(w)$ is a ball of that space (a \emph{cylinder}) whose measure is $2^{-K(w)}$. Figure~\ref{fig:cylinders} shows how the cylinders of the running example are nested. At each step the current cylinder is divided into pieces according to the next valuation $a$, the piece of valuation $a$ occupying the fraction $2^{-a}$ (so the pieces are $\tfrac12,\tfrac14,\tfrac18,\dots$), and the word $w$ is the sequence of pieces chosen. The consequence for what follows is that the Haar weight of a word is the probability that independent draws $a_1,a_2,\dots$ from the geometric law $\Prob(a=k)=2^{-k}$ reproduce it: valuation words of $2$-adic integers are i.i.d.\ geometric. This is the Terras--Everett model \citep{terras,everett}.

\subsection{Heights, survivors and the coefficient stopping time}\label{sec:survivors}
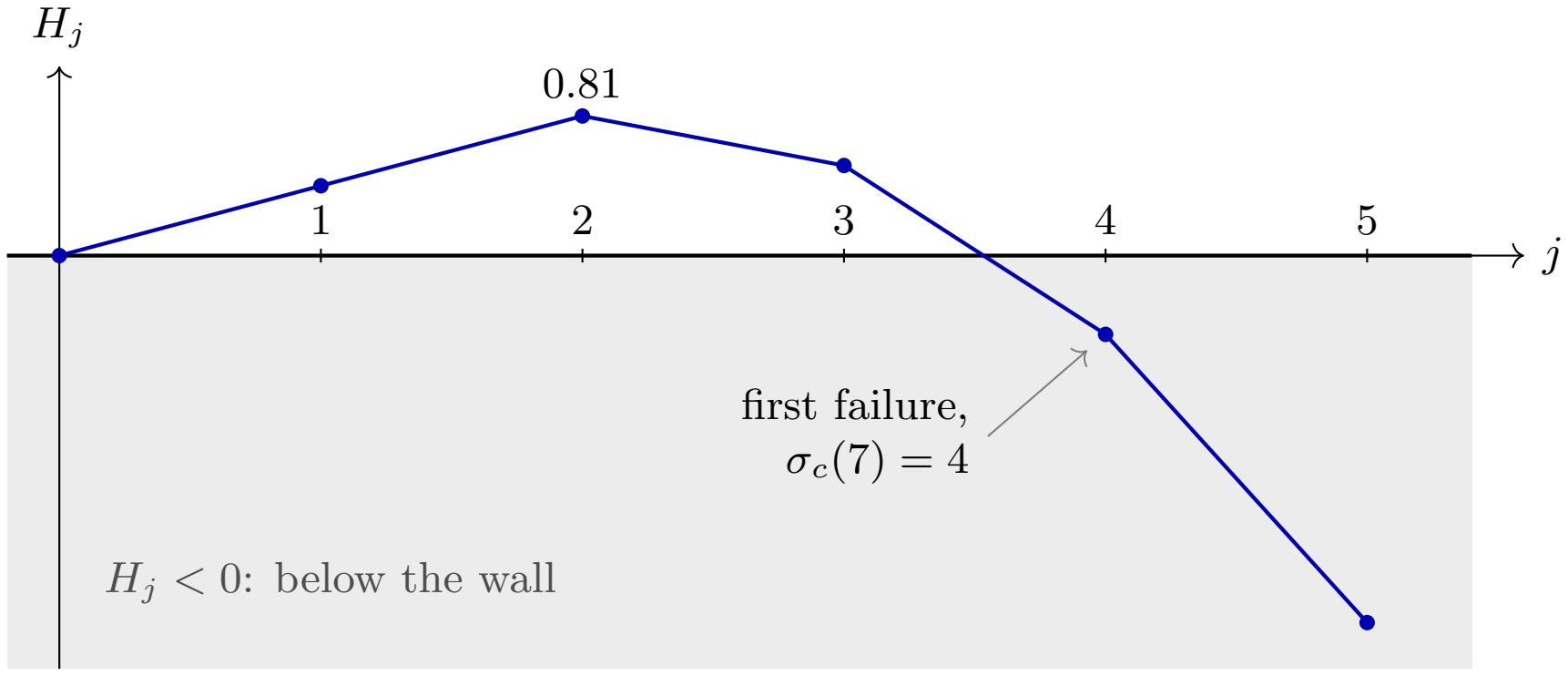
\begin{figure}[ht]
\centering
\begin{tikzpicture}[x=1.9cm,y=1.25cm,font=\footnotesize]
\fill[gray!15] (-0.2,0) rectangle (5.4,-2.4);
\draw[->] (-0.2,0) -- (5.6,0) node[right] {$j$};
\draw[->] (0,-2.4) -- (0,1.1) node[above] {$H_j$};
\foreach \j in {1,...,5} \draw (\j,0.04) -- (\j,-0.04) node[above=2pt] {\j};
\draw[thick] (-0.2,0) -- (5.4,0);
\node[anchor=west,gray!60!black] at (0.1,-1.9) {$H_j<0$: below the wall};
\draw[thick,blue!70!black] (0,0) -- (1,0.4055) -- (2,0.8109) -- (3,0.5232) -- (4,-0.4576) -- (5,-2.1316);
\foreach \j/\v in {0/0,1/0.4055,2/0.8109,3/0.5232,4/-0.4576,5/-2.1316} \fill[blue!70!black] (\j,\v) circle (1.6pt);
\node[above] at (2,0.8109) {$0.81$};
\node[anchor=east,align=right] (ff) at (3.55,-1.05) {first failure,\\$\sg(7)=4$};
\draw[->,gray] (ff.east) -- (3.93,-0.55);
\end{tikzpicture}
\caption{The height path $j\mapsto H_j$ of the word $w=(1,1,2,3,4)$ of $n=7$ (Table~\ref{tab:running}). Each step adds $\log3-a\log2$, which is positive only for $a=1$. The path stays above the wall $H=0$ for three steps, which makes $(1,1,2)$ a survivor of length $3$, and crosses it at $j=4$.}\label{fig:path}
\end{figure}

A step of the map multiplies by $3$ and divides by $2^a$. Over $j$ steps the net multiplicative factor is the coefficient $3^j/2^{K_j}$ of the partial block, and its logarithm is the \emph{height}
\[
H_j=j\log3-K_j\log2=\sum_{i=1}^{j}\big(\log3-a_i\log2\big).
\]
Thus $H_j\ge0$ means that the partial block has not yet contracted: $3^j\ge2^{K_j}$. We call a word $w=(a_1,\dots,a_r)$ a \emph{survivor} if $H_j\ge0$ for every $1\le j\le r$, that is, if \emph{every} partial block has coefficient at least $1$, and we write $\Om_r$ for the set of survivors of length $r$. For $n$ odd, the \emph{coefficient stopping time} $\sg(n)$ is the first $j$ at which the height of the orbit of $n$ becomes negative; so $\sg(n)>r$ exactly when the word of $n$ is a survivor of length $r$. In the running example $H_4(7)=-0.4576<0$ and $\sg(7)=4$; at that moment the orbit has fallen below its starting value, $T^4(7)=5<7$ (Figure~\ref{fig:path}). That a negative height forces the orbit down, once $n$ is large compared to a threshold that depends only on $j$, is the content of Lemma~\ref{lem:guard} below.

A word with small valuations ($a=1$ gains $\log\tfrac32\approx0.405$) climbs, a word with large valuations falls, and the Haar law of the valuations has mean $\E a=2$, so a typical step changes the height by $\log3-2\log2=-\log\tfrac43\approx-0.288$. Survivors of long length are therefore atypical, and counting them with their Haar weights,
\[
Z_r=\sum_{w\in\Om_r}2^{-K(w)},
\]
is the same as asking for the density of odd integers whose coefficient stopping time exceeds $r$ (Proposition~\ref{prop:cylinder}). By the dictionary of Section~\ref{sec:cylinders}, $Z_r$ is also the probability that a random walk with i.i.d.\ steps $\log3-a\log2$ stays nonnegative for $r$ steps; this is made precise in Section~\ref{sec:flow}.

\subsection{The survivor ensemble as a statistical-mechanical system}\label{sec:ensemble}
The data above define a statistical-mechanical system whose configurations are histories. Its partition function is
\[
Z_r(\beta,t)=\sum_{w\in\Om_r}2^{-\beta K(w)}\,D_w^{\,t},
\]
where $D_w$ is the \emph{reduced denominator} of the full block $B_w$, defined as follows. The block $x\mapsto(3^rx+C_w)/2^{K}$ has the rational fixed point $x_w=C_w/(2^{K}-3^r)$ ($2^K\ne3^r$ since $\log3/\log2$ is irrational). Put $G_w=|3^r-2^{K}|$, $d_w=\gcd(G_w,C_w)$ and $D_w=G_w/d_w$, so that $D_w$ is the denominator of $x_w$ in lowest terms. For the running example, $G_w=|243-2048|=1805$, $C_w=347$ is prime and $\gcd(1805,347)=1$, hence $D_w=1805$ and $x_w=347/1805$. The dictionary with the usual vocabulary is as follows.
\begin{center}\small\renewcommand{\arraystretch}{1.15}
\begin{tabular}{p{.32\textwidth}p{.55\textwidth}}
\textit{Statistical mechanics} & \textit{Collatz ensemble}\\ \hline
microstate & a survivor word $w\in\Om_r$ (a history of $r$ steps)\\
system size & the horizon $r$\\
energy & $K(w)\log2$, i.e.\ minus the logarithm of the Haar weight\\
inverse temperature $\beta$ & exponent of the Haar weight $2^{-\beta K}$; $\beta=1$ is the weight that is a probability\\
field $t$ & coupling to the arithmetic observable $\log D_w$\\
hard wall & the survivor constraint $H_j\ge0$\\
free energy, pressure & $\lim_r r^{-1}\log Z_r(\beta,t)$\\
\end{tabular}
\end{center}
The weighting by $D_w^{\,t}$ is the way in which arithmetic enters: $D_w$ records how rapidly the denominators of the fixed points of the blocks grow along the history, and it is the quantity through which integer orbits are compared with histories in Part~I.

The first part of this series \citep{paper1}, referred to here as Part~I, developed the thermodynamic formalism of this system. Its principal results are the sector envelope and the resulting two-branch pressure as a function of $(\beta,t)$ (Theorems~5.3 and~5.6 there); the transfer of weighted statistics from the ensemble to intervals of consecutive odd integers with relative error $3^r/M$ (Theorem~13.1); the exact reduced-denominator escape inequality (Theorem~11.1); and the cancellation-transport and modular-return theorems (Theorems~12.1--12.2). At $(\beta,t)=(1,0)$ the pressure equals
\[
\begin{gathered}
F(1)=s(\kappa)-\log3\approx-0.055,\\
\kappa=\frac{\log3}{\log2},\qquad s(k)=k\log k-(k-1)\log(k-1),
\end{gathered}
\]
and the optimizing mean valuation (the \emph{fluid optimizer}) is $k_*(1)=\kappa\approx1.585$. In thermodynamic language Part~I determined the \emph{free energy} of the ensemble.

\subsection{Questions addressed in this paper}\label{sec:questions}
Knowledge of the free energy is the beginning of a statistical-mechanical analysis, not its end. The questions that follow are the standard ones, and the present paper answers them at the simplest point of the phase diagram, $(\beta,t)=(1,0)$, where there is no denominator weight and the ensemble is the Haar-weighted survivor ensemble itself.
\begin{itemize}
\item \emph{Finite-size structure.} How does $Z_r$ behave beyond its exponential rate? What is the exponent of the power-law correction and what is its prefactor?
\item \emph{State.} What is the infinite-volume limit of the conditioned (Gibbs) measure on histories? How does a typical survivor history look at the scale $\sqrt r$? Is the limiting state a fixed point of an exact renormalization flow in the horizon?
\item \emph{Arithmetic perturbation.} How do the denominators $D_w$ enter, and which of their ingredients are irrelevant in the renormalization-group sense, that is, die out under the flow and leave the statistics of the state unchanged?
\item \emph{Relation to the integers.} On which scale can the exact ensemble results be compared with the actual integers $1,3,5,\dots$, and what do the integer data show on that scale?
\end{itemize}
It turns out that at $(\beta,t)=(1,0)$ the ensemble is, exactly, a centered random walk with a hard wall after exponential tilting; its critical state is the Bessel-$3$ process; and the whole arithmetic content is carried by one integer-valued quantity, the common divisor $d_w=\gcd(G_w,C_w)$. The remainder of the introduction states the results.

\subsection{Summary of results}\label{sec:results}
Throughout, $g=\log3$, $h=\log2$, $H_j=jg-hK_j$ is the height of a history, and $\Om_r=\{H_j\ge0,\ j\le r\}$.
\begin{enumerate}
\item \emph{Exact flow and Markov structure} (Section~\ref{sec:flow}). With $a_i$ independent and $\Prob(a=k)=2^{-k}$, $Z_r(1,0)$ is the probability that the walk $S_n=\sum_{i\le n}(g-ha_i)$ stays nonnegative up to time $r$. The survival function $U_n(y)$ of the walk started at height $y\ge0$ satisfies the closed recursion \eqref{eq:flow}; in the variable $V=-\log U$ it is the lattice analogue \eqref{eq:hopfcole} of Polchinski's equation. The history law conditioned on survival is an exact Markov chain with kernel \eqref{eq:kernel} (Theorem~\ref{thm:markov}).
\item \emph{The zero-drift tilt} (Section~\ref{sec:tilt}). The exponential tilt $\theta_*=\log_2\frac\kappa{\kappa-1}-1\approx0.438$ makes the step centered with variance $\sigma^2=g(g-h)$. Tilted valuations are geometric with mean $\kappa$, the fluid optimizer of Part~I, and the normalizer is $\rho=e^{F(1)}\approx0.9465$, the Part~I pressure. For every $r$, $Z_r(1,0)\le\rho^r$ (Proposition~\ref{prop:tilt}).
\item \emph{Sharp asymptotics of the partition function} (Section~\ref{sec:SA}). Using the Sparre Andersen identity, we prove
\[
r^{3/2}\rho^{-r}Z_r(1,0)-\Phi(\{r\kappa\})\longrightarrow0,\qquad\Phi(u)=\sum_{m\ge0}b_m\,A(\{u-m\kappa\}),
\]
with an explicit function $A$ and explicit coefficients $b_m=\rho^{-m}Z_m(1,0)$ (Theorem~\ref{thm:prefactor}). The exponent $3/2$ is the boundary exponent of the wall, and the prefactor is a superposition of rotated sawtooth functions with a dense set of discontinuities at the points $\{m\kappa\}$; it reflects the lattice offset $\{r\kappa\}$ of the terminal height. The exact recursion $rZ_r=\sum_{j=1}^r\Prob(H_j>0)Z_{r-j}$ underlies the proof.
\item \emph{The critical state} (Section~\ref{sec:critical}). Memorylessness of the geometric law gives the positive harmonic function of the killed tilted walk in closed form, $V(y)=y+\E_yO$ with $O$ the overshoot at exit, together with a uniform exponential bound on $O$ (Proposition~\ref{prop:V}). Under a ratio-limit hypothesis (Hypothesis~\ref{hyp:RL}), implied by local limit theorems for killed walks, the finite-dimensional marginals of the conditioned law converge, along all $r$, to the Doob transform of the centered walk by $V$, which has Bessel-$3$ scaling (Theorem~\ref{thm:critical}). The exponent $3/2$ of item~3 appears as the logarithmic free-energy defect of composing two survivor blocks (Remark~\ref{rem:composition}).
\item \emph{Numerical confirmation} (Section~\ref{sec:numerics}). Exact computation to horizon $12\,000$ confirms the asymptotics of item~3 to $4\times10^{-13}$ in the Sparre Andersen recursion and to within $0.5\%$ in the explicit prefactor. The exact conditioned drift at horizon $60\,000$ agrees with the Bessel-$3$ value to within $1.5\%$, and its extrapolation to infinite horizon to within $1.3\%$. A sieve of the first $2^{34}$ odd integers reproduces the ensemble survival density to within $0.6\%$ for $r\le150$, which is $6.4\ln M$.
\item \emph{Denominators at the critical state} (Section~\ref{sec:denominator}). The logarithm of the reduced denominator satisfies the exact identity $hK_r-\log D_w=-H_r-\log(1-e^{-H_r})+\log d_w$, and the escape observable of Part~I obeys the sharpened inequality of Theorem~\ref{thm:B2}, whose proof is the single divisibility $d_w\mid x_r-n$.
\item \emph{Stability under the arithmetic perturbation} (Section~\ref{sec:stability}). The translation term of the affine blocks is irrelevant at the critical state (Proposition~\ref{prop:translation}). The common divisor has the exact expectation formula of Proposition~\ref{prop:C2id}, which turns the problem into return probabilities of the block on $\Z/m\Z$, and it obeys the modular selection rule of Proposition~\ref{prop:selection} (for example $7\nmid3^r-2^K$ for all odd $r$), confirmed by exact modular dynamic programmes. Conjecture~\ref{conj:C2} proposes that $\log d_w$ is tight.
\item \emph{Transfer to the integers} (Section~\ref{sec:integers}). A logarithmic bound on the coefficient stopping time, $\sg(n)\le A\ln n$, together with finite verification, reduces the convergence of all orbits to explicit thresholds (Proposition~\ref{prop:reduction}). For independent Haar-random starting values this bound holds almost surely for every $A>1/|F(1)|\approx18.19$ (Proposition~\ref{prop:BC}), and the extinction scale of the survivor density is computed.
\end{enumerate}

\subsection{Relation to earlier work}
The representation of the coefficient stopping time of the $3x+1$ map through a random walk with steps $\log3-a\log2$ and geometric $a$ is due to Terras \citep{terras} and Everett \citep{everett}. Lagarias and Weiss \citep{lagariasweiss} and Kontorovich and Lagarias \citep{kontorovich} developed random-walk and branching models of this kind, including large-deviation estimates; Applegate and Lagarias \citep{applegate03,applegatetrees} studied the statistics of stopping times and of the preimage trees; Tao \citep{tao} proved that almost all orbits attain almost bounded values; and Part~I \citep{paper1} introduced the denominator-weighted ensemble and its thermodynamic formalism; the rational cycles and their denominators are the subject of \citep{lagarias90}. The present paper takes the walk representation as its starting point and adds the exact flow and Markov structure for the conditioned law, the identification of the zero-drift tilt with the fluid phase of Part~I, the sharp survival asymptotics with explicit oscillating prefactor, the critical state with its explicit harmonic function, and the exact treatment of the arithmetic perturbation.

\subsection{A short glossary}\label{sec:glossary}
The paper uses several terms from probability and statistical physics. They are defined where they first occur, and collected here for orientation.
\begin{description}
\item[Killed random walk] \citep{spitzerbook,lawlerlimic} A random walk that is stopped (``killed'') the first time it enters a forbidden region, here the negative half-line. Survival of the walk is the survivor constraint.
\item[Exponential tilting] \citep{esscher,dembozeitouni} Reweighting each path by $e^{\theta S_n}$ and renormalizing. It changes the drift of the walk at an explicit, computable cost, and is used to turn the negative-drift walk into a centered one (Section~\ref{sec:tilt}).
\item[Harmonic function, Doob transform] \citep{doob} A positive function $V$ on the states of a killed walk with $\E_y V(Y_1;\text{no kill})=V(y)$. Reweighting the transition probabilities by $V(y')/V(y)$ gives a new Markov chain, the Doob $h$-transform, which is the original walk conditioned never to be killed (Section~\ref{sec:critical}).
\item[Bessel process] \citep{revuzyor} The radial part of Brownian motion in $\R^d$. In dimension $d=3$ it started at $0$ leaves $0$ immediately and never returns; it is the scaling limit of a centered walk conditioned to stay positive.
\item[Renormalization-group flow] \citep{wilson,wilsonkogut,kadanoff,delamotte} A recursion that integrates out part of the degrees of freedom and records the effect on the remaining ones. Here the horizon $r$ plays the role of the scale and one step of the flow removes the first valuation (Section~\ref{sec:flow}). A perturbation is \emph{irrelevant} if it dies out under the flow and \emph{relevant} if it grows.
\item[Critical state] The scale-free limiting state of the conditioned walk, invariant under the diffusive rescaling; the only length scale is $\sqrt r$.
\end{description}

\subsection{Correspondence with Part I}\label{sec:dictionary}
\begin{figure}[p]
\centering
\begin{tikzpicture}[x=1cm,y=1cm,
  box/.style={draw,rounded corners=2pt,text width=3.95cm,minimum height=0.95cm,inner sep=3pt,align=left,font=\scriptsize},
  old/.style={box,fill=gray!14},
  new/.style={box,fill=blue!10},
  ident/.style={very thick,blue!55!black},
  refine/.style={thin,black!70},
  input/.style={thin,dashed,black!70}]
\node[font=\small\bfseries] at (0,1.0) {Part I \citep{paper1}};
\node[font=\small\bfseries] at (8.3,1.0) {This paper};
\node[old] (P4) at (0,-0.00) {Block renormalization and effective potentials (Secs.~\mbox{7--8})};
\node[old] (P1) at (0,-1.22) {Survivor ensemble, Haar weight $2^{-K(w)}$, $Z_r(\beta,t)$ (Sec.~3)};
\node[old] (P2) at (0,-2.44) {Pressure $F(\beta)$, fluid optimizer $k_*(1)=\kappa$ (Thm.~5.6)};
\node[old] (P5) at (0,-3.66) {Hard-compatibility work $Z_{r+s}/(Z_rZ_s)$ (Sec.~9)};
\node[old] (P3) at (0,-4.88) {Divisor-sector envelope, restricted pressure (Thms.~5.3, \mbox{5.8})};
\node[old] (P7) at (0,-6.10) {Cancellation transport and modular returns (Thms.~\mbox{12.1--12.2})};
\node[old] (P6) at (0,-7.32) {Signed escape and divergence condition (Thms.~\mbox{11.1--11.2})};
\node[old] (P9) at (0,-8.54) {Logarithmic-form gap (Lem.~5.1)};
\node[old] (P8) at (0,-9.76) {Haar transfer, guard $U^*_r$, no stationary law (Thm.~13.1, Sec.~13.2)};
\node[new] (Q1) at (8.3,-0.00) {Walk dictionary and exact flow (Sec.~\ref{sec:flow})};
\node[new] (Q4) at (8.3,-1.08) {Critical state, harmonic function $V$ (Sec.~\ref{sec:critical})};
\node[new] (Q3) at (8.3,-2.16) {Sparre Andersen asymptotics, prefactor $\Phi$ (Sec.~\ref{sec:SA})};
\node[new] (Q2) at (8.3,-3.24) {Zero-drift tilt, $\rho=e^{F(1)}$ (Sec.~\ref{sec:tilt})};
\node[new] (Q5) at (8.3,-4.32) {Composition defect $\frac32\log\frac{rs}{r+s}$ (Rem.~\ref{rem:composition})};
\node[new] (Q8) at (8.3,-5.40) {Divisor identity, selection rule, tightness (Sec.~\ref{sec:stability})};
\node[new] (Q6) at (8.3,-6.48) {Exact escape identity, sharpened inequality (Sec.~\ref{sec:denominator})};
\node[new] (Q7) at (8.3,-7.56) {Translation term irrelevant (Prop.~\ref{prop:translation})};
\node[new] (Q9) at (8.3,-8.64) {Transfer to integers, $\mathrm S(A)$, extinction scale (Sec.~\ref{sec:integers})};
\node[new] (Q10) at (8.3,-9.72) {Numerical tests (Sec.~\ref{sec:numerics})};
\draw[ident] (P1.east) -- (Q1.west);
\draw[ident] (P4.east) -- (Q1.west);
\draw[ident] (P2.east) -- (Q2.west);
\draw[ident] (P5.east) -- (Q5.west);
\draw[ident] (P6.east) -- (Q6.west);
\draw[refine] (P1.east) -- (Q3.west);
\draw[refine] (P1.east) -- (Q4.west);
\draw[refine] (P2.east) -- (Q3.west);
\draw[refine] (P4.east) -- (Q4.west);
\draw[refine] (P3.east) -- (Q8.west);
\draw[refine] (P7.east) -- (Q8.west);
\draw[refine] (P6.east) -- (Q8.west);
\draw[refine] (P6.east) -- (Q7.west);
\draw[refine] (P8.east) -- (Q9.west);
\draw[input] (P9.east) -- (Q6.west);
\draw[input] (P8.east) -- (Q10.west);
\begin{scope}[shift={(0,-11.1)},font=\scriptsize]
\draw[ident] (0.5,0) -- (1.5,0) node[right,black] {identification};
\draw[refine] (4.0,0) -- (5.0,0) node[right,black] {refinement};
\draw[input] (7.3,0) -- (8.3,0) node[right,black] {input or test};
\end{scope}
\end{tikzpicture}
\caption{The relation between Part~I and this paper as a network. Boxes on the left are the results of \citep{paper1} that are used here (with their locations there); boxes on the right are the corresponding results of this paper. The relation is many-to-many: for instance the survivor ensemble of Part~I reappears in the exact flow, in the sharp asymptotics and in the critical state, and the divisor results of Part~I jointly feed the analysis of the common divisor $d_w$.}\label{fig:network}
\end{figure}
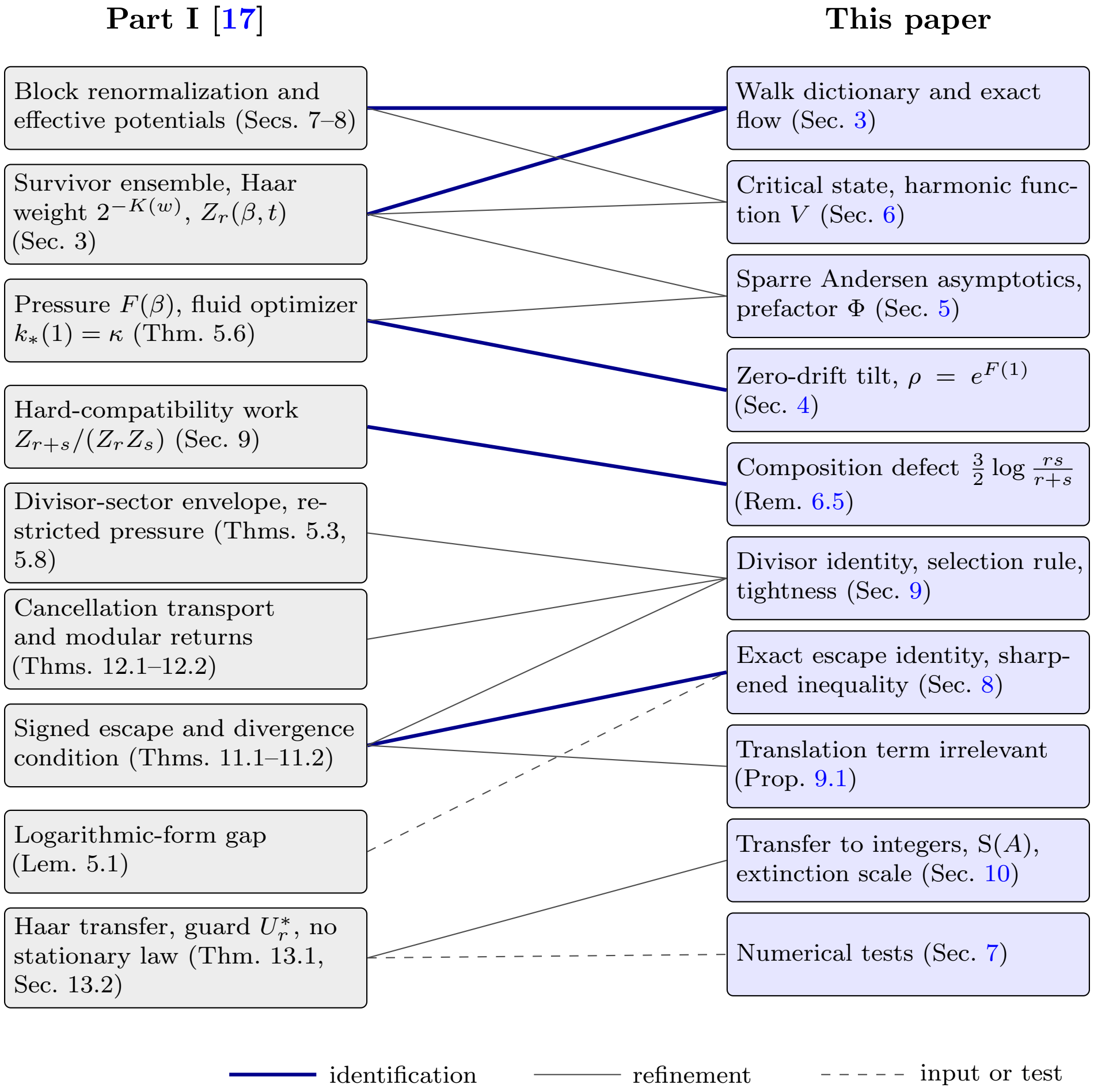

The two papers are not related by a one-to-one dictionary. A single object of Part~I is typically refined in several places here, and several objects of Part~I feed one result here. Figure~\ref{fig:network} therefore draws the relation as a network: the boxes on the left are the results of \citep{paper1} used in this paper, those on the right are the corresponding results here, and each line is one connection. Three kinds of connection occur.
\begin{itemize}
\item \emph{Identification} (thick lines): the same object, rewritten. The survivor ensemble of Part~I is the survival probability of a walk; the fluid optimizer and the pressure are the mean of the zero-drift tilted law and the logarithm of its normalizer; the block renormalization is the exact flow in the horizon, with the wall carried exactly; the hard-compatibility work is the logarithmic free-energy defect $\tfrac32\log\frac{rs}{r+s}$ of composing two survivor blocks; the escape quantity of Part~I is the exact identity of Section~\ref{sec:denominator}.
\item \emph{Refinement} (thin lines): a statement of Part~I whose finer structure is determined here. Examples are the finite-size asymptotics of $Z_r$ and the infinite-volume state, the translation term and the divisor in the escape identity, and the divisor-sector envelope and cancellation-transport results of Part~I, which are the large-deviation and return-probability input for Conjecture~\ref{conj:C2}.
\item \emph{Input or test} (dashed lines): a result of Part~I used as an ingredient (the logarithmic-form gap in the escape identity), or an experiment that tests it (the sieve of Section~\ref{sec:numerics} against the Haar transfer window and the absence of a stationary law on the integers).
\end{itemize}

\subsection{Organization and conventions}
Section~\ref{sec:notation} fixes notation and records the inputs from Part~I. Sections~\ref{sec:flow}--\ref{sec:critical} develop the exact flow, the tilt, the sharp asymptotics and the critical state; Section~\ref{sec:numerics} reports the numerical tests; Sections~\ref{sec:denominator}--\ref{sec:stability} treat the arithmetic; Section~\ref{sec:integers} connects the ensemble with the integers; Section~\ref{sec:discussion} discusses the results and directions for further work. Each section begins with an overview and, where the argument is technical, an orientation in plain terms, and each proof states its outline before the steps, so that the paper can be read at two levels. Worked examples on the running example $n=7$ and on small horizons accompany the main definitions.

Classical results used without proof are cited where they are used: the Sparre Andersen identity (Theorem~\ref{thm:SAclassical}), Gnedenko's local limit theorem (Lemma~\ref{lem:cr}), the invariance principle for conditioned walks (Theorem~\ref{thm:critical}(3)), and Matveev's bound on linear forms in logarithms (Corollary~\ref{cor:marginal}). The conclusions of Theorem~\ref{thm:critical} are stated under Hypothesis~\ref{hyp:RL}, and Conjecture~\ref{conj:C2} is stated as a conjecture. All numerical results are reproducible from the code and data of the accompanying repository \texttt{collatz-paper2-lean} (\url{https://github.com/umdsid/collatz-paper2-lean}), which also contains a Lean~4 formalization of the algebraic components in the style of Part~I (Appendices~\ref{app:code} and~\ref{app:lean}).

%% file: sections/s02_notation.tex
\section{Notation and inputs from Part~I}\label{sec:notation}
\noindent\textbf{Overview.} This section fixes the notation used throughout and records the four results of Part~I that are used. Everything is stated for a word $w=(a_1,\dots,a_r)$ of positive integers; Section~\ref{sec:intro} explains where words, blocks and survivors come from. As a reading aid we evaluate every symbol on the running example of the introduction, $n=7$, $w=(1,1,2,3,4)$ (Table~\ref{tab:running}): $K_j=1,2,4,7,11$; $H_j=0.4055,\,0.8109,\,0.5232,\,-0.4576,\,-2.1316$; the full block has $A_w=3^5=243$, $B_w=2^{11}=2048$, $C_w=347$, hence $G_w=1805$, $d_w=1$ and $D_w=1805$. Two points deserve attention. First, the survivor condition constrains \emph{all} partial blocks $B_{w,j}$ through the heights $H_j$, $j\le r$; here $(1,1,2)$ is a survivor of length $3$, while $w$ is not a survivor of any length $\ge4$. Second, the denominators $G_w$, $d_w$, $D_w$ refer to the \emph{full} block $B_w=B_{w,r}$ only.

We write $g=\log3$, $h=\log2$, $\kappa=g/h\approx1.58496$. For a word $w=(a_1,\dots,a_r)$ with $a_i\ge1$ let $K_j=a_1+\dots+a_j$ and $H_j=jg-hK_j$. The survivor set is $\Om_r=\{w:H_j\ge0,\ 1\le j\le r\}$; since $\kappa$ is irrational, $H_j\neq0$ for $j\ge1$. The Haar weight of the cylinder of $w$ is $2^{-K(w)}$ and
\[
Z_r(\beta,t)=\sum_{w\in\Om_r}e^{-\beta hK(w)+t\log D_w},\qquad Z_r(1,0)=\sum_{w\in\Om_r}2^{-K(w)}.
\]
The affine block of $w$ is $x\mapsto(A_wx+C_w)/B_w$ with $A_w=3^r$, $B_w=2^{K}$, $C_w=\sum_{i=1}^r3^{r-i}2^{K_{i-1}}$. We write $G_w=|A_w-B_w|$, $d_w=\gcd(G_w,C_w)$, $D_w=G_w/d_w$. The entropy function is $s(k)=k\log k-(k-1)\log(k-1)$ and $F(1)=s(\kappa)-g\approx-0.054979$ is the pressure at $(\beta,t)=(1,0)$ \citep{paper1}.

We use from \citep{paper1}: (i) the finite-interval Haar transfer with relative error $3^r/M$ and the exact first-failure guard $U_r^*=\max_{j\le r}j3^{j-1}/(2^{b_j}-3^j)$, $b_j=\min\{b:2^b>3^j\}$ (Theorem~13.1; Lean modules G158--G159); (ii) the displacement identity $d_w=\gcd(G_w,y-n)$ for an integer block $n\mapsto y$ (Section~11); (iii) the logarithmic-form gap lemma $|rg-hK|\ge c(r+1)^{-C}$, from the lower bounds for linear forms in logarithms of Baker--W\"ustholz and Matveev \citep{bakerwustholz,matveev} (Lemma~5.1); (iv) the necessary condition $\limsup_rr^{-1}(hK_r-\log D_r)\le0$ for divergent orbits (Theorem~11.2). The inputs (ii) and (iv) are re-derived in Section~\ref{sec:denominator}, so that the argument of this paper is self-contained.

%% file: sections/s03_flow.tex
\section{The exact flow}\label{sec:flow}
\noindent\textbf{Overview.} Part~I studies sums of $2^{-K(w)}$ over valuation words that pass a multiplicative test at every prefix. In this section the sum is identified with a probability: the probability that a one-dimensional random walk with a particular step law has not yet gone below zero. The identification is the Terras--Everett model \citep{terras,everett}, and it organizes the computation of the whole paper: a single exact one-step recursion (Proposition~\ref{prop:flow}) from which both the finite-size values of $Z_r(1,0)$ and the Markov structure of the conditioned ensemble (Theorem~\ref{thm:markov}) follow by short, fully explicit arguments.

\noindent\textbf{In plain terms.} The introduction explained that valuation words of odd $2$-adic integers are i.i.d.\ geometric (Figure~\ref{fig:cylinders}), and that a word is a survivor when its height path stays above the wall (Figure~\ref{fig:path}). Hence ``the density of odd integers that have not yet contracted after $r$ steps'' is the probability that a random walk, whose steps are $\log3-a\log2$ with $a$ geometric, has not yet touched the negative half-line. A small case makes the statement concrete. For $r=3$ the survivor words are $(1,1,1)$, $(1,1,2)$ and $(1,2,1)$, with Haar weights $\tfrac18$, $\tfrac1{16}$ and $\tfrac1{16}$ (the words $(1,1,3)$, $(1,2,2)$ and every word with $a_1\ge2$ or $a_2\ge3$ leave the half-line), so $Z_3(1,0)=\tfrac14$: one quarter of the odd integers have coefficient stopping time larger than $3$. The rest of the section builds the machinery that computes such numbers recursively and describes the typical survivor. The central observation is that to compute the survival probability over $n+1$ steps from height $y$ it suffices to condition on the first step and ask the same question from the new height over $n$ steps; this closes the computation on the single function $y\mapsto U_n(y)$.

\subsection{The walk dictionary}
\begin{proposition}[Walk dictionary]\label{prop:dict}
Let $a_1,a_2,\dots$ be i.i.d.\ positive integers with $\Prob(a=k)=2^{-k}$, $k\ge1$. Put $X_i=g-ha_i$, $S_n=X_1+\dots+X_n$ and, for $y\in\R$, $\tau_y=\inf\{n\ge1:\ y+S_n<0\}$ (the first time the walk started at $y$ is negative). Then on every word $H_j=S_j$, and
\[
Z_r(1,0)=U_r(0),\qquad\text{where}\quad U_n(y):=\Prob(\tau_y>n).
\]
\end{proposition}
\begin{proof}
\emph{Step 1: the law of a word.} The numbers $2^{-k}$, $k\ge1$, sum to $1$ (geometric series), so they define a probability on $\{1,2,\dots\}$. For independent copies, the probability of the particular word $w=(a_1,\dots,a_r)$ is the product $\prod_i2^{-a_i}=2^{-K(w)}$. In other words, the weight $2^{-K(w)}$ that Part~I calls the Haar weight of the $2$-adic cylinder of $w$ is exactly the probability that the first $r$ draws equal $w$.

\emph{Step 2: heights.} By definition $H_j=jg-hK_j=\sum_{i\le j}(g-ha_i)=S_j$.

\emph{Step 3: the survivor event.} A word lies in $\Om_r$ iff $H_j\ge0$ for $1\le j\le r$, i.e.\ iff $S_j\ge0$ for all $j\le r$, i.e.\ iff $\tau_0>r$. Summing the probabilities of Step~1 over $w\in\Om_r$ gives $\Prob(\tau_0>r)=\sum_{w\in\Om_r}2^{-K(w)}=Z_r(1,0)$.
\end{proof}
This is the Terras--Everett model \citep{terras,everett}: $U_r(0)$ is the natural density of odd integers whose coefficient stopping time exceeds $r$ (that is what the finite-interval transfer theorem of \citep{paper1} quantifies). We record one feature of the step distribution that will matter repeatedly.

\begin{lemma}[Lattice structure]\label{lem:lattice}
$X$ takes values in the set $g-h\N$, which lies in a lattice of span $h$. Consequently
\begin{equation}\label{eq:lattice}
S_r\in rg+h\Z=h(\theta_r+\Z),\qquad\theta_r:=\{r\kappa\}\in(0,1)\quad(r\ge1).
\end{equation}
In particular $S_r\neq0$ for $r\ge1$, so $\{S_r\ge0\}=\{S_r>0\}$.
\end{lemma}
\begin{proof}
$S_r=rg-hK_r$ with $K_r\in\Z$, and $rg=h\cdot r\kappa=h(\lfloor r\kappa\rfloor+\theta_r)$, so $S_r=h(\theta_r+\lfloor r\kappa\rfloor-K_r)\in h(\theta_r+\Z)$. Because $\kappa=\log3/\log2$ is irrational ($2^p=3^q$ has no integer solutions with $q\ge1$), $\theta_r\notin\{0\}$ for $r\ge1$, hence $S_r\ne0$.
\end{proof}
The irrationality of $\kappa$ enters the formalism only here: it fixes the offset $\theta_r$ of the lattice on which the terminal height lives, and (Section~\ref{sec:SA}) it is the origin of an oscillating prefactor in the asymptotics of $Z_r$.

\subsection{Flow, composition, Markov structure}
\begin{proposition}[Exact flow and composition]\label{prop:flow}
$U_0\equiv1$ on $[0,\infty)$ and, for $y\ge0$ and $n\ge0$,
\begin{equation}\label{eq:flow}
U_{n+1}(y)=\sum_{a\ge1}2^{-a}\,\mathbf 1\{y+g-ha\ge0\}\,U_n(y+g-ha).
\end{equation}
More generally, for $n,m\ge0$,
\begin{equation}\label{eq:composition}
U_{n+m}(y)=\E\big[\mathbf 1\{\tau_y>n\}\,U_m(y+S_n)\big].
\end{equation}
\end{proposition}
\begin{proof}
For \eqref{eq:flow}, condition on the first draw $a_1=a$. The walk is at height $y_1=y+g-ha$. If $y_1<0$ the walk has already died and the contribution is $0$. If $y_1\ge0$, the walk survives $n+1$ steps iff the \emph{remaining} walk, which started at $y_1$ and is driven by $a_2,a_3,\dots$, survives $n$ more steps. The remaining draws are independent of $a_1$ and have the same law, so this has probability $U_n(y_1)$. Summing over $a$ with weights $2^{-a}$ gives \eqref{eq:flow}. For \eqref{eq:composition}, condition on $(a_1,\dots,a_n)$ in exactly the same way: survival up to time $n+m$ means survival up to time $n$ (event $\{\tau_y>n\}$, which is determined by $a_1,\dots,a_n$) and then survival of the walk restarted at $y+S_n$ for $m$ further steps, which has probability $U_m(y+S_n)$.
\end{proof}
\noindent\emph{Reading \eqref{eq:flow}.} It is a ``renormalization group'' in the most literal sense: the horizon $n$ plays the role of an RG time, one step of the flow removes the first valuation, and the wall at $0$ is carried exactly (it appears as the indicator). The set of states, $y\ge0$, is never enlarged, so there are no generated couplings: the flow is closed on the single function $U_n$. This is what makes the next section possible.

\begin{remark}[Relation to Polchinski's equation]\label{rem:polchinski}
Put $V_n=-\log U_n$ on $[0,\infty)$ and $V_n=+\infty$ on $(-\infty,0)$. Then \eqref{eq:flow} reads
\begin{equation}\label{eq:hopfcole}
V_{n+1}(y)=-\log\E\big[e^{-V_n(y+X)}\big].
\end{equation}
In words: apply the transition operator of the walk to $e^{-V_n}$ and take $-\log$. This ``exponentiate, average, take the logarithm'' structure is what Polchinski's exact renormalization group equation \citep{polchinski,wegner} does to an effective action: $e^{-V}$ is the weight of the low modes after the high modes have been integrated out, and the heat-kernel convolution is the integration. To see the correspondence concretely, pass to a diffusive scaling limit with the drift removed. Then $e^{-V}=U$ solves $\partial_tU=\tfrac12\partial_y^2U$ with the Dirichlet condition $U(0)=0$, and a direct computation, $U''=(V'^2-V'')e^{-V}$, shows that $V$ solves
\[
\partial_tV=\tfrac12\big(V''-V'^2\big),
\]
the Hopf--Cole transform \citep{hopf,cole} of the heat equation. This is the zero-dimensional (single-mode, quantum-mechanical) form of Polchinski's equation. The wall is the boundary condition $V=+\infty$, and the stationary profile of the equation is $V^*=-\log y$, i.e.\ $U\propto y$, which is the harmonic function of the wall (Section~\ref{sec:critical}). We use all this only as a guide to which questions to ask (fixed points, relevant and irrelevant perturbations). We make \emph{no claim} about the field-theoretic Polchinski flow with its momentum-shell cutoff; what is proved in this paper concerns the lattice recursion \eqref{eq:hopfcole} only.
\end{remark}

\begin{theorem}[Markov structure of the conditioned law]\label{thm:markov}
Let $\mu_r=\mu_{r,1,0}$ be the probability measure on $\Om_r$ with weights $2^{-K(w)}/Z_r(1,0)$ and let $y_j=H_j(w)$. Then under $\mu_r$ the sequence $(a_1,\dots,a_r)$ is a Markov chain, in general time-inhomogeneous: for $0\le j<r$ and every surviving prefix $w_j=(a_1,\dots,a_j)\in\Om_j$,
\begin{equation}\label{eq:kernel}
\mu_r\big(a_{j+1}=a\ \big|\ w_j\big)=\frac{2^{-a}\,\mathbf 1\{y_j+g-ha\ge0\}\,U_{r-j-1}(y_j+g-ha)}{U_{r-j}(y_j)},
\end{equation}
and the marginal law of the prefix is
\begin{equation}\label{eq:prefixmarginal}
\mu_r(w_j)=2^{-K_j}\,\frac{U_{r-j}(y_j)}{U_r(0)} .
\end{equation}
\end{theorem}
\begin{proof}
\emph{Outline.} The probability of a prefix under $\mu_r$ is the total weight of its admissible completions, divided by $Z_r$; the total weight of completions only depends on where the prefix left the walk, i.e.\ on $y_j$.

\emph{Step 1 (prefix marginal).} Fix a surviving prefix $w_j$. A completion $v=(a_{j+1},\dots,a_r)$ is admissible iff $w_jv\in\Om_r$, i.e.\ iff the walk started at $y_j$ and driven by $v$ stays $\ge0$ for $r-j$ steps. The weight of $w_jv$ is $2^{-K_j}2^{-K(v)}$, so
\[
\sum_{v:\,w_jv\in\Om_r}2^{-K(w_jv)}=2^{-K_j}\sum_{v}2^{-K(v)}\mathbf 1\{v\text{ survives from }y_j\}=2^{-K_j}\,U_{r-j}(y_j),
\]
because the weights $2^{-K(v)}$ are the probabilities of the draws, as in Step~1 of Proposition~\ref{prop:dict}. Dividing by $Z_r(1,0)=U_r(0)$ gives \eqref{eq:prefixmarginal}. (As a check, summing \eqref{eq:prefixmarginal} over all surviving prefixes of length $j$ gives, by \eqref{eq:composition} with $y=0$, $\sum_{w_j\in\Om_j}2^{-K_j}U_{r-j}(y_j)/U_r(0)=\E[\mathbf 1\{\tau_0>j\}U_{r-j}(S_j)]/U_r(0)=1$.)

\emph{Step 2 (kernel).} By definition of conditional probability, $\mu_r(a_{j+1}=a\mid w_j)=\mu_r(w_ja)/\mu_r(w_j)$. Apply \eqref{eq:prefixmarginal} at levels $j+1$ and $j$ and use $K_{j+1}=K_j+a$, $y_{j+1}=y_j+g-ha$: the ratio is $2^{-a}U_{r-j-1}(y_j+g-ha)/U_{r-j}(y_j)$, if $w_ja$ survives, and $0$ otherwise. The expression depends on the past only through $(j,y_j)$, which is the Markov property.
\end{proof}
\noindent\emph{Interpretation.} \eqref{eq:kernel} is a Doob $h$-transform with a \emph{space-time} harmonic function: the free kernel $2^{-a}$ is reweighted by the ratio of the survival probabilities one step later and now. By \eqref{eq:flow} the denominator is exactly the sum of the numerators over $a$, so the kernel sums to $1$. As $r\to\infty$ the dependence on the time-to-go $r-j$ should disappear and the kernel should converge to the time-homogeneous transform with the harmonic function of the wall; this is the content of Section~\ref{sec:critical}.

\par\smallskip{\small\raggedright\noindent\textit{Lean 4 appendix.} The recursion \eqref{eq:flow} is implemented over $\mathbb Q$ with an integer-only survival test in \texttt{CollatzCritical/Survivors.lean}, and the values of Example~\ref{ex:small} are checked there by \texttt{\#guard}; see Appendix~\ref{app:lean}. The paper-1 counterparts are the survivor joint partition (G83) and the first-failure bound (G158).\par}

\begin{example}[Small horizons, in detail]\label{ex:small}
The exact values $Z_r(1,0)$ for $r=0,\dots,8$ are
\[
1,\ \tfrac12,\ \tfrac38,\ \tfrac14,\ \tfrac{13}{64},\ \tfrac{19}{128},\ \tfrac18,\ \tfrac{113}{1024},\ \tfrac{367}{4096}.
\]
We verify $r\le2$ by hand using \eqref{eq:flow}. $r=1$: from $y=0$, $a=1$ gives $y_1=g-h=\log\tfrac32\ge0$, and $a\ge2$ gives $g-2h=\log\tfrac34<0$. So $Z_1=2^{-1}=\tfrac12$. $r=2$: from $y_1=\log\tfrac32$ the steps $a=1$ (height $\log\tfrac94$) and $a=2$ (height $\log\tfrac98$) survive, while $a=3$ (height $\log\tfrac9{16}<0$) does not, so $U_1(y_1)=\tfrac12+\tfrac14=\tfrac34$. Hence $Z_2=2^{-1}U_1(y_1)=\tfrac38$, and the surviving words are $(1,1)$ and $(1,2)$ with weights $\tfrac14$ and $\tfrac18$. The kernel \eqref{eq:kernel} gives $\mu_2(a_2=1\mid a_1=1)=\tfrac{1/2}{3/4}=\tfrac23$, in agreement with $\tfrac{1/4}{3/8}$; and \eqref{eq:prefixmarginal} gives $\mu_2(a_1=1)=\tfrac{(1/2)(3/4)}{3/8}=1$, as it must, since $(1)$ is the only length-$1$ prefix that survives. The remaining values of the list are generated by the same recursion (code: \texttt{code/n1\_survival.py}, Lean: \texttt{Survivors.lean}); in Section~\ref{sec:SA} they are verified a second time through an independent identity.
\end{example}

%% file: sections/s04_tilt.tex
\section{The zero-drift tilt}\label{sec:tilt}
\noindent\textbf{Overview.} The walk of Proposition~\ref{prop:dict} has negative drift, $\E X=g-2h=-\log\tfrac43\approx-0.288$ (the mean of $a$ is $2$, and $2h>g$). Staying nonnegative for $r$ steps is therefore a large-deviation event and $Z_r(1,0)$ decays exponentially. The classical way to handle this (Cram\'er; also called \emph{exponential tilting} or \emph{Esscher transform} \citep{esscher,dembozeitouni}) is to change the probability so that the unlikely behavior becomes typical: reweight each path by $e^{\theta S_n}$ for a suitable $\theta$, so that under the new law the walk has \emph{zero} drift. The price of the change of measure is explicit (an exponential factor $\rho^n$ and a weight $e^{-\theta S_n}$ that depends on the endpoint), and what is left after paying it is a centered walk with a wall, which is a classical object (Section~\ref{sec:critical}). The point of this section is that, for Collatz valuations, every quantity in this scheme is explicit, and that the normalizer $\rho$ is exactly the pressure $e^{F(1)}$ of Part~I.

\noindent\textbf{In plain terms.} The survivor condition forces a negative-drift walk to behave, for $r$ steps, as though its drift were zero; this is unlikely, and the unlikeliness is the factor $\rho^r$. The tilt is the exact bookkeeping of this cost. Concretely, the Haar law gives valuation $a=1$ with probability $0.5$, $a=2$ with $0.25$, and so on (mean $2$); the tilted law gives $a=1,2,3,4$ with probabilities $0.631,\,0.233,\,0.086,\,0.032$ (a geometric law of mean $\kappa\approx1.585$), under which the mean change of the height per step is $g-\kappa h=0$. The ensemble of survivors is thus the ensemble of paths of a centered walk, which is a much better-understood object, up to an explicit weight $e^{-\theta_*\times(\text{terminal height})}$. The number $\theta_*\approx0.438$ is determined by one requirement only (zero drift), and the computation that produces it is shown in full below, so that nothing is introduced without derivation.

\medskip\noindent\textbf{Why this particular tilt.} Let $\varphi(\theta)=\E e^{\theta X}$. Summing the geometric series $\sum_{k\ge1}2^{-k}e^{\theta(g-hk)}=e^{\theta g}\sum_k2^{-(1+\theta)k}$,
\begin{equation}\label{eq:mgf}
\varphi(\theta)=\frac{e^{\theta g}}{2^{1+\theta}-1}\qquad(\theta>-1).
\end{equation}
Reweighting the law of one step by $e^{\theta x}/\varphi(\theta)$ gives a new step distribution whose mean is $(\log\varphi)'(\theta)$ (differentiate $\log\varphi$: the derivative of a log moment-generating function is the tilted mean). We want that mean to be zero, i.e.\ we want the critical point of $\log\varphi$. This is the value $\theta_*$ below.

\begin{proposition}[Tilt identity]\label{prop:tilt}
\begin{enumerate}
\item $\log\varphi$ is strictly convex on $(-1,\infty)$ and attains its minimum at
\[
\theta_*=\log_2\!\Big(\frac{\kappa}{\kappa-1}\Big)-1\approx0.43803,\qquad\text{characterized by } 2^{1+\theta_*}=\frac{\kappa}{\kappa-1}.
\]
\item $\displaystyle\rho:=\varphi(\theta_*)=(\kappa-1)\,e^{\theta_*g}=\exp\big(s(\kappa)-g\big)=e^{F(1)}\approx0.946505$, where $s(k)=k\log k-(k-1)\log(k-1)$.
\item Define $\Ps$ on $\mathcal F_n=\sigma(a_1,\dots,a_n)$ by $\dd\Ps/\dd\Prob|_{\mathcal F_n}=\rho^{-n}e^{\theta_*S_n}$. Under $\Ps$ the $a_i$ are i.i.d.\ \emph{geometric},
\[
\Ps(a=k)=\kappa^{-1}(1-\kappa^{-1})^{k-1}\qquad(k\ge1),
\]
with mean $\kappa$. The step $X$ is centered, $\Es X=0$, with variance $\sigma^2=g(g-h)=\log3\,\log\tfrac32\approx0.44545$ and exponential moments of all orders $<\lambda_0:=h^{-1}\log\frac\kappa{\kappa-1}\approx1.438$ in the direction $-X$.
\item For all $n\ge0$ and $y\ge0$,
\begin{equation}\label{eq:tiltid}
U_n(y)=\rho^n\,e^{\theta_*y}\ \Es\big[e^{-\theta_*(y+S_n)};\ \tau_y>n\big]\ \le\ \rho^n e^{\theta_*y}.
\end{equation}
In particular $Z_r(1,0)\le\rho^r=e^{rF(1)}$ for every $r\ge0$.
\end{enumerate}
\end{proposition}
\begin{proof}
(1) \emph{Convexity.} $\log\varphi$ is the logarithm of a moment generating function of a non-degenerate random variable, hence strictly convex (H\"older's inequality). \emph{Critical point.} From \eqref{eq:mgf}, $\log\varphi(\theta)=\theta g-\log(2^{1+\theta}-1)$, so
\[
(\log\varphi)'(\theta)=g-h\,\frac{2^{1+\theta}}{2^{1+\theta}-1}.
\]
This vanishes iff $\dfrac{2^{1+\theta}}{2^{1+\theta}-1}=\dfrac gh=\kappa$, i.e.\ iff $2^{1+\theta}=\kappa(2^{1+\theta}-1)$, i.e.\ $2^{1+\theta}(\kappa-1)=\kappa$, which is the stated value. (Numerically $\kappa/(\kappa-1)=2.70951$, $\log_22.70951=1.43803$.)

(2) From $2^{1+\theta_*}-1=\frac\kappa{\kappa-1}-1=\frac1{\kappa-1}$ and \eqref{eq:mgf}, $\rho=(\kappa-1)e^{\theta_*g}$. To compare with $s(\kappa)-g$, note $g=\kappa h$ and, from the definition of $\theta_*$, $h\theta_*=\log\kappa-\log(\kappa-1)-h$. Hence $\theta_*g=\kappa\,h\theta_*=\kappa\log\kappa-\kappa\log(\kappa-1)-g$ and
\[
\begin{aligned}\log\rho&=\log(\kappa-1)+\kappa\log\kappa-\kappa\log(\kappa-1)-g\\&=\kappa\log\kappa-(\kappa-1)\log(\kappa-1)-g=s(\kappa)-g .\end{aligned}
\]
This equals $F(1)$: in Part~I, $F(\beta)=\max_{1\le k\le\kappa}[s(k)-\beta kh]$, and at $\beta=1$ the unconstrained maximizer of $s(k)-kh$ is $k=2$ (the derivative is $\log\frac k{k-1}-h$), which lies \emph{above} the allowed range $k\le\kappa$, so the maximum over $[1,\kappa]$ is at the endpoint $k=\kappa$, giving $s(\kappa)-\kappa h=s(\kappa)-g$.

(3) \emph{The tilted step law.} By definition of the change of measure the one-step law is $\Ps(a=k)=2^{-k}e^{\theta_*(g-hk)}/\rho=(e^{\theta_*g}/\rho)\,2^{-(1+\theta_*)k}$, i.e.\ geometric with ratio $q=2^{-(1+\theta_*)}=(\kappa-1)/\kappa$ (by (1)); a geometric law on $\{1,2,\dots\}$ with ratio $q$ has success probability $1-q=\kappa^{-1}$ and mean $1/(1-q)=\kappa$. The normalization is automatic: $\varphi(\theta_*)=\rho$ is, by construction, the sum of the unnormalized weights. Therefore $\Es X=g-h\kappa=0$, which is the defining property of $\theta_*$. The variance of a geometric variable with ratio $q$ is $q/(1-q)^2=\kappa(\kappa-1)$, so $\sigma^2=h^2\kappa(\kappa-1)=(h\kappa)(h\kappa-h)=g(g-h)$. The exponential moment $\Es e^{-\lambda X}=e^{-\lambda g}\Es e^{\lambda ha}$ is finite iff $e^{\lambda h}q<1$, i.e.\ $\lambda<h^{-1}\log\frac1q=\lambda_0$.

(4) \emph{Undoing the tilt.} By (3), for every event $E\in\mathcal F_n$, $\Prob(E)=\Es[\rho^ne^{-\theta_*S_n};E]$. Write $e^{-\theta_*S_n}=e^{\theta_*y}e^{-\theta_*(y+S_n)}$ and take $E=\{\tau_y>n\}$. On this event $y+S_n\ge0$, so $e^{-\theta_*(y+S_n)}\le1$, and $\Es[\,\cdot\,;\tau_y>n]\le\Ps(\tau_y>n)\le1$. This gives \eqref{eq:tiltid}; for $y=0$ it is $Z_r(1,0)\le\rho^r$ by Proposition~\ref{prop:dict}.
\end{proof}
\noindent\emph{What the proposition says in words.} After paying the exponential cost $\rho^n$ for removing the drift, the survivor ensemble is the \emph{centered} walk, killed when it goes negative, weighted by $e^{-\theta_*\times(\text{terminal height})}$ (and $e^{\theta_*y}$ for the starting height). Histories that end high are penalized exponentially, so the weight concentrates on terminal heights of order $1$; this is the mechanism behind the $r^{-3/2}$ law of Section~\ref{sec:SA}. The mean $\kappa$ of the tilted law is Part~I's fluid optimizer $k_*(1)=\kappa$, and $\rho=e^{F(1)}$ is its pressure; what is new here is that this optimizer is exactly the zero-drift tilt (so the ``fluid phase'' of Part~I \emph{is} the critical walk), and that \eqref{eq:tiltid} gives a rigorous bound at \emph{finite} $r$ (Part~I proves the limit, not a bound for every $r$).

\begin{lemma}[Terminal-lattice decomposition]\label{lem:terminal}
With $\theta_r=\{r\kappa\}$,
\begin{equation}\label{eq:terminal}
Z_r(1,0)=\rho^r\sum_{m\ge0}e^{-\theta_*h(\theta_r+m)}\ \Ps\big(\tau_0>r,\ H_r=h(\theta_r+m)\big),
\end{equation}
and, without the survival constraint,
\begin{equation}\label{eq:terminal2}
\Prob(H_r>0)=\rho^r\sum_{m\ge0}e^{-\theta_*h(\theta_r+m)}\ \Ps\big(H_r=h(\theta_r+m)\big).
\end{equation}
\end{lemma}
\begin{proof}
Take $y=0$ in \eqref{eq:tiltid} and split the expectation according to the value of $H_r=S_r$. By \eqref{eq:lattice} the possible nonnegative values are $h(\theta_r+m)$ with $m=\lfloor r\kappa\rfloor-K_r\in\{0,1,2,\dots\}$ (a negative $m$ would give a negative height, and $\theta_r>0$ rules out $H_r=0$). On the event $\{H_r=h(\theta_r+m)\}$ the factor $e^{-\theta_*S_r}$ is the constant $e^{-\theta_*h(\theta_r+m)}$, which gives \eqref{eq:terminal}. For \eqref{eq:terminal2} perform the same change of measure for the event $\{H_r>0\}$ without the killing constraint.
\end{proof}
\noindent The factor $e^{-\theta_*h(\theta_r+m)}$ is the reason $\theta_r$ survives in the large-$r$ asymptotics: the terminal height is not a continuous variable, it lives on a lattice whose offset $\theta_r$ jumps around quasi-periodically with $r$, and the weight depends on that offset. This is the (only) mechanism by which the arithmetic of $\kappa$ reaches the sharp asymptotics.

%% file: sections/s05_SA.tex
\section{Sharp survival asymptotics from the Sparre Andersen identity}\label{sec:SA}
\noindent\textbf{Overview.} Lemma~\ref{lem:terminal} suggests $Z_r(1,0)\approx\rho^r\,r^{-3/2}\,\Phi_r$, where the prefactor $\Phi_r$ depends on $\theta_r$. The classical route to such a statement is a local limit theorem for the walk killed at $0$; we describe in Remark~\ref{rem:LLT} what that route gives. Here we follow a more economical route that needs no theory of killed walks at all: the survival probabilities of any random walk are \emph{generated by the unkilled one-time marginals} through the Sparre Andersen identity. Because the unkilled marginals are negative-binomial distribution functions for our walk, everything below is explicit, and the only analytic input is Gnedenko's local limit theorem for sums of i.i.d.\ lattice variables.

\noindent\textbf{In plain terms.} Why should the correction to the exponential decay be $r^{-3/2}$? A centered walk survives $r$ steps with probability of order $r^{-1/2}$. But $Z_r$ weights each surviving path by $e^{-\theta_*\times(\text{terminal height})}$, which strongly favors paths that end within $O(1)$ of the wall, and the probability that a surviving path ends within $O(1)$ of the wall is a further factor of order $r^{-1}$: the product is $r^{-3/2}$. The constant in front depends on the lattice position of the terminal height, which is $\{r\kappa\}$; since $\kappa$ is irrational this phase is equidistributed, so the prefactor cannot be a constant. The Sparre Andersen identity computes the whole object from one-time marginals of the unconstrained walk, which for Collatz are negative-binomial distribution functions. The reader who wishes to see the mechanism at work before the general statement can read Example~\ref{ex:SAcheck} first.

\subsection{The Sparre Andersen identity, in the form we use}
\begin{theorem}[Sparre Andersen \citep{sparreandersen,feller,spitzer}]\label{thm:SAclassical}
For a random walk $S_n$ with i.i.d.\ real increments and $|z|<1$,
\[
\sum_{n\ge0}z^n\,\Prob\big(S_1\ge0,\dots,S_n\ge0\big)=\exp\Big(\sum_{n\ge1}\frac{z^n}{n}\Prob(S_n\ge0)\Big).
\]
\end{theorem}
We use the following classical theorem (Feller \citep{feller}, Vol.~II, Sects.~XII.6--XII.7; Spitzer \citep{spitzer}), which is the single external ingredient of this section, and we recall the mechanism behind it. The left side is the generating function of the survival probabilities $p_n=\Prob(S_1\ge0,\dots,S_n\ge0)$, a quantity that depends on the whole path. The right side involves only $\Prob(S_n\ge0)$, a one-time marginal. The bridge between the two is a \emph{cyclic-permutation argument}: for exchangeable increments, rearranging $X_1,\dots,X_n$ cyclically does not change the law of $S_n$, and a path whose partial sums are all positive is distinguished among its $n$ rotations by the place where the minimum of the cyclic path is attained. Counting rotations by their first-minimum location gives the factor $1/n$ in the exponent. In terms of the generating functions this is a statement that $\log\sum p_nz^n$ is a sum over ``cyclic classes'' of paths, which is what the exponential encodes. The identity is the first of the Wiener--Hopf factorization identities of fluctuation theory.

\paragraph{Specialization to Collatz.}
In our setting $\Prob(S_n=0)=0$ for $n\ge1$ (Lemma~\ref{lem:lattice}), so $\Prob(S_n\ge0)=\Prob(H_n>0)$ and $p_n=Z_n(1,0)$ by Proposition~\ref{prop:dict}. The right-hand side is explicit:
\begin{equation}\label{eq:negbin}
\Prob(H_n>0)=\Prob\big(2^{K_n}<3^n\big)=\Prob\big(K_n\le\lfloor n\kappa\rfloor\big)=\sum_{K=n}^{\lfloor n\kappa\rfloor}\binom{K-1}{n-1}2^{-K},
\end{equation}
because $K_n=a_1+\dots+a_n$ with $a_i$ geometric has the negative-binomial law $\Prob(K_n=K)=\binom{K-1}{n-1}2^{-K}$. Differentiating the identity of Theorem~\ref{thm:SAclassical} (if $f=e^{c}$ then $f'=c'f$, so $nf_n=\sum_{j\le n}jc_jf_{n-j}$) gives an \emph{exact recursion for the survivor partition functions that involves no walk at all}:
\begin{equation}\label{eq:Zrecursion}
r\,Z_r(1,0)=\sum_{j=1}^{r}\Prob(H_j>0)\,Z_{r-j}(1,0),\qquad Z_0=1.
\end{equation}

\begin{example}[Checking \eqref{eq:Zrecursion} by hand]\label{ex:SAcheck}
$\Prob(H_1>0)=\Prob(a=1)=\tfrac12$ and, with $\lfloor2\kappa\rfloor=3$, $\Prob(H_2>0)=\Prob(K_2\le3)=\tfrac14+\tfrac18+\tfrac18=\tfrac12$ (the words $(1,1)$, $(1,2)$, $(2,1)$ with weights $\tfrac14,\tfrac18,\tfrac18$). Then
\[
1\cdot Z_1=\tfrac12\cdot1=\tfrac12,\qquad 2Z_2=\tfrac12Z_1+\tfrac12Z_0=\tfrac14+\tfrac12=\tfrac34\ \Rightarrow\ Z_2=\tfrac38,
\]
which is the value found by direct enumeration in Example~\ref{ex:small}. With $\lfloor3\kappa\rfloor=4$ one gets $\Prob(H_3>0)=\Prob(K_3\le4)=\tfrac18+3\cdot\tfrac1{16}=\tfrac5{16}$, and $3Z_3=\tfrac12Z_2+\tfrac12Z_1+\tfrac5{16}Z_0=\tfrac3{16}+\tfrac4{16}+\tfrac5{16}=\tfrac34$, so $Z_3=\tfrac14$, again as in Example~\ref{ex:small}.
\end{example}
\noindent We also checked \eqref{eq:Zrecursion} against the dynamic programme for $Z_r$ up to $r=12\,000$: the maximum relative error is $4\times10^{-13}$ (\texttt{code/sparre\_andersen.py}).

\subsection{Normalizing out the exponential rate}
By \eqref{eq:tiltid} and \eqref{eq:terminal2}, $Z_r\le\rho^r$ and $\Prob(H_r>0)\le\rho^r$. It is therefore natural to rescale: put
\begin{equation}\label{eq:bc}
b_r=\rho^{-r}Z_r(1,0)\ (b_0=1),\qquad c_r=\frac{\rho^{-r}}{r}\,\Prob(H_r>0)\quad(r\ge1).
\end{equation}
Replacing $z$ by $z/\rho$ in the identity (the change of variable $z\mapsto z/\rho$ normalizes the coefficients to be at most $1$, so that the series converge on the whole unit disk) gives
\begin{equation}\label{eq:SA}
\sum_{r\ge0}b_rz^r=\exp\Big(\sum_{r\ge1}c_rz^r\Big),\qquad r\,b_r=\sum_{j=1}^rj\,c_j\,b_{r-j}\qquad(|z|<1),
\end{equation}
where $b_r\le1$ and $rc_r\le1$. The sequence $c$ is the \emph{L\'evy sequence} of a compound-Poisson interpretation that organizes the proof below: \eqref{eq:SA} says $b=e^{s}\cdot(\text{law of a compound Poisson sum with jump intensities }c_j)$, with $s=\sum_jc_j$ (finite by Lemma~\ref{lem:cr}).

\begin{lemma}[Asymptotics of $c_r$]\label{lem:cr}
Define, for $u\in[0,1)$,
\[
A(u)=\frac{h}{\sigma\sqrt{2\pi}}\ \frac{e^{-\theta_*hu}}{1-e^{-\theta_*h}}.
\]
There is $C_0<\infty$ with $c_r\le C_0r^{-3/2}$ for all $r\ge1$, and $\ r^{3/2}c_r-A(\theta_r)\to0$ as $r\to\infty$.
\end{lemma}
\begin{proof}
\emph{Outline.} By \eqref{eq:terminal2}, $rc_r$ is the exponentially weighted probability that a centered lattice walk ends at a small positive height; for a centered walk this probability is of order $r^{-1/2}$ (a local limit theorem), and the weight $e^{-\theta_*h(\theta_r+m)}$ makes the sum over heights converge geometrically.

\emph{Step 1 (formula).} Dividing \eqref{eq:terminal2} by $\rho^r\,r$,
\[
r\,c_r=\sum_{m\ge0}e^{-\theta_*h(\theta_r+m)}\ \Ps\big(H_r=h(\theta_r+m)\big).
\]
\emph{Step 2 (local limit theorem).} Under $\Ps$, $H_r=S_r$ is a sum of $r$ i.i.d.\ centered variables supported on a lattice of span $h$ (the lattice $g-h\N\subset g+h\Z$; it is \emph{minimal}, i.e.\ no sublattice of larger span contains the support, because the support contains two consecutive points). The variance is $\sigma^2$. Gnedenko's local limit theorem \citep{gnedenko} states
\[
\sup_{z\in rg+h\Z}\Big|\ \sqrt r\ \Ps(S_r=z)-\frac{h}{\sigma\sqrt{2\pi}}e^{-z^2/(2\sigma^2r)}\Big|\longrightarrow0 .
\]
In particular $\Ps(S_r=z)\le C_1r^{-1/2}$ for all $z$ and $r$.

\emph{Step 3 (summing over the heights).} The terms of Step~1 are bounded by $C_1r^{-1/2}e^{-\theta_*hm}$, which is summable in $m$ uniformly in $r$. For each fixed $m$, $z=h(\theta_r+m)$ stays bounded, so the Gaussian factor tends to $1$. By dominated convergence in $m$,
\[
\sqrt r\ r\,c_r-\frac{h}{\sigma\sqrt{2\pi}}\sum_{m\ge0}e^{-\theta_*h(\theta_r+m)}\longrightarrow0,
\]
and the geometric series is $\sum_me^{-\theta_*h(\theta_r+m)}=e^{-\theta_*h\theta_r}/(1-e^{-\theta_*h})$, which is $A(\theta_r)\sigma\sqrt{2\pi}/h$. Dividing by $r^{1/2}\cdot r=r^{3/2}$ gives $r^{3/2}c_r-A(\theta_r)\to0$, and the bound $c_r\le C_0r^{-3/2}$ follows by inserting $\Ps(S_r=z)\le C_1r^{-1/2}$ into Step~1 and summing the geometric series in $m$.
\end{proof}
Consequently $s:=\sum_{r\ge1}c_r<\infty$ and, letting $z\uparrow1$ in \eqref{eq:SA} (monotone convergence), $\sum_{r\ge0}b_r=e^{s}$. Numerically $s\approx2.054$.

\subsection{The survival prefactor}
\noindent\textbf{Mechanism: one dominant index.} Equation \eqref{eq:SA} says that $b$ is the exponential (under convolution) of $c$, and $c_r\sim r^{-3/2}$ is a \emph{heavy-tailed} sequence, in the sense that it decays only polynomially. For the exponential of a heavy-tailed sequence there is a classical principle (the ``one big jump'' or subexponential principle, see \citep{choverney}): $b_r$ is dominated by the scenarios in which exactly \emph{one} of the Poisson ``jumps'' is large, of size $r-m$, while everything else conspires to make up a small total $m$. The probability weight of ``everything else totaling $m$'' is exactly $b_m$ (the same object at smaller index), and the large jump contributes $c_{r-m}$. This suggests $b_r\approx\sum_mb_m\,c_{r-m}$, which, with $c_{r-m}\approx(r-m)^{-3/2}A(\theta_{r-m})\approx r^{-3/2}A(\{\theta_r-m\kappa\})$, is exactly the prefactor $\Phi$ below. The phases $\theta_{r-m}=\{\theta_r-m\kappa\}$ are the reason the answer is not a constant. The following theorem makes this mechanism precise.
\begin{theorem}[Survival prefactor]\label{thm:prefactor}
Define, for $u\in[0,1)$,
\begin{equation}\label{eq:Phi}
\Phi(u)=\sum_{m\ge0}b_m\,A\big(\{u-m\kappa\}\big),\qquad b_m=\rho^{-m}Z_m(1,0).
\end{equation}
The series converges absolutely and uniformly in $u$, and
\[
r^{3/2}\rho^{-r}Z_r(1,0)-\Phi(\{r\kappa\})\longrightarrow0\qquad(r\to\infty).
\]
\end{theorem}
\begin{proof}
\emph{Setup.} Let $c^{(k)}$ denote the $k$-fold convolution of the sequence $c=(c_j)_{j\ge1}$ with itself, $c^{(0)}=\delta_0$. Expanding the exponential in \eqref{eq:SA} and comparing coefficients, $b_r=\sum_{k\ge0}c^{(k)}_r/k!$ (the sum is finite since $c^{(k)}_r=0$ for $k>r$). Note also the phase identity $\theta_{r-m}=\{\theta_r-m\kappa\}$, since $(r-m)\kappa=r\kappa-m\kappa$. Write $\Sigma_k=\sum_rc^{(k)}_r=s^k$.

\emph{Step 1 (a uniform bound).} We claim that for $k\ge1$, $r\ge1$,
\begin{equation}\label{eq:unif}
c^{(k)}_r\le C_0\,k\,B^{k-1}\,r^{-3/2},\qquad B:=2^{3/2}(1+s).
\end{equation}
For $k=1$ this is Lemma~\ref{lem:cr}. Suppose it holds for $k$ and write $c^{(k+1)}_r=\sum_{j=1}^{r-1}c_j\,c^{(k)}_{r-j}$. In each term either $j\le r/2$, so $r-j\ge r/2$ and $c^{(k)}_{r-j}\le C_0kB^{k-1}(r/2)^{-3/2}$, and the sum of the $c_j$ is at most $s$; or $j>r/2$, so $c_j\le C_0(r/2)^{-3/2}$ and the sum of $c^{(k)}_{r-j}$ is at most $\Sigma_k=s^k$. Hence
\[
\begin{aligned}
c^{(k+1)}_r&\le2^{3/2}C_0\,r^{-3/2}\big(s\,kB^{k-1}+s^k\big)\\
&\le C_0\,r^{-3/2}\big(kB^k+B^k\big)=C_0(k+1)B^kr^{-3/2},
\end{aligned}
\]
using $2^{3/2}s\le B$ and $2^{3/2}s^k\le B^k$ (true since $B\ge2^{3/2}s$ and $k\ge1$). This is \eqref{eq:unif} for $k+1$.

\emph{Step 2 (one big index at fixed $k$).} We show that for each $k\ge1$,
\begin{equation}\label{eq:onebig}
r^{3/2}c^{(k)}_r-k\sum_{j\ge0}c^{(k-1)}_j\,A\big(\{\theta_r-j\kappa\}\big)\longrightarrow0\qquad(r\to\infty).
\end{equation}
The right side is the ``$k$ ways to choose which of the $k$ factors carries the large index'', times the convolution of the other $k-1$. For $k=1$ this is Lemma~\ref{lem:cr}, because $c^{(0)}=\delta_0$. Assume \eqref{eq:onebig} for $k$ and split $c^{(k+1)}_r=\sum_{j=1}^{r-1}c_jc^{(k)}_{r-j}$ at a fixed level $J$ into three parts.
\begin{itemize}
\item \emph{Small $j\le J$} (the factor $c_j$ is small, $c^{(k)}_{r-j}$ is large). For fixed $j$ the induction hypothesis applied at the index $r-j$ gives $r^{3/2}c^{(k)}_{r-j}=k\sum_ic^{(k-1)}_iA(\{\theta_r-(i+j)\kappa\})+o(1)$ (we used $\theta_{r-j}=\{\theta_r-j\kappa\}$ and $(r/(r-j))^{3/2}\to1$). Multiplying by $c_j$ and summing over $j\le J$ gives, as $J\to\infty$, $k\sum_nA(\{\theta_r-n\kappa\})\sum_{i+j=n}c_jc^{(k-1)}_i=k\sum_nc^{(k)}_nA(\{\theta_r-n\kappa\})$.
\item \emph{Large $j$ with $r-j\le J$} (the factor $c^{(k)}$ is small, $c_{r-j}$ is large). By Lemma~\ref{lem:cr}, $r^{3/2}c_{r-j}=A(\{\theta_r-j\kappa\})+o(1)$ for fixed $r-j$; summing against $c^{(k)}_j$ gives $\sum_jc^{(k)}_jA(\{\theta_r-j\kappa\})$ as $J\to\infty$.
\item \emph{Middle range $J<j<r-J$.} Here both $j$ and $r-j$ exceed $J$, and one of them is at least $r/2$. By the uniform bound of Step~1 this part is at most $C\,r^{-3/2}\epsilon_J$, with $\epsilon_J=\sum_{i>J}(c_i+c^{(k)}_i)\to0$ as $J\to\infty$ (tails of convergent series).
\end{itemize}
Letting first $r\to\infty$ and then $J\to\infty$, the sum of the first two bullets is $(k+1)\sum_nc^{(k)}_nA(\{\theta_r-n\kappa\})+o(1)$ and the third bullet is negligible. This is \eqref{eq:onebig} for $k+1$.

\emph{Step 3 (summing over $k$).} By \eqref{eq:unif}, $r^{3/2}c^{(k)}_r/k!\le C_0B^{k-1}/(k-1)!$, which is summable in $k$; dominated convergence therefore allows us to pass to the limit termwise in $r^{3/2}b_r=\sum_k r^{3/2}c^{(k)}_r/k!$. Using \eqref{eq:onebig},
\[
r^{3/2}b_r-\sum_{k\ge1}\frac1{(k-1)!}\sum_jc^{(k-1)}_jA(\{\theta_r-j\kappa\})\to0,
\]
and, interchanging the (absolutely convergent) sums, $\sum_{k\ge1}\frac{c^{(k-1)}_j}{(k-1)!}=\sum_{k'\ge0}\frac{c^{(k')}_j}{k'!}=b_j$. So $r^{3/2}b_r-\sum_jb_jA(\{\theta_r-j\kappa\})\to0$. Since $0\le A\le A(0)$ and $\sum_jb_j=e^{s}<\infty$, the series for $\Phi$ converges uniformly.
\end{proof}

\begin{corollary}[Shape of the prefactor]\label{cor:prefactor}
\begin{enumerate}
\item $\Phi$ is bounded and strictly positive. The function $A$ is real-analytic and decreasing on $(0,1)$ with the jump $A(0)-A(1^-)=h/(\sigma\sqrt{2\pi})\approx0.41432$ at the endpoint (it is a ``sawtooth''). Hence $\Phi$ has a jump of size $b_m\,h/(\sigma\sqrt{2\pi})$ exactly at $u=\{m\kappa\}$, for each $m\ge0$; since $\kappa$ is irrational these points are distinct and \emph{dense} in $[0,1)$, and the jumps are summable.
\item The mean of $\Phi$ is $\int_0^1\Phi=e^{s}/(\theta_*\sigma\sqrt{2\pi})$ with $s=\sum_{r\ge1}c_r\approx2.054$, numerically $10.65$; this is to be compared with the fitted constant $10.644$ of Section~\ref{sec:numerics}.
\item $\Phi(0^+)-\Phi(1^-)=h/(\sigma\sqrt{2\pi})$ exactly (only the $m=0$ term jumps at $u=0$, as $b_0=1$).
\end{enumerate}
\end{corollary}
\begin{proof}
(1) The $m$-th term $b_mA(\{u-m\kappa\})$ is smooth except where $u-m\kappa$ crosses an integer, i.e.\ at $u=\{m\kappa\}$, where it jumps by $b_m[A(0)-A(1^-)]$. By irrationality of $\kappa$ the points $\{m\kappa\}$ are distinct, and by Weyl's theorem dense. (2) $\int_0^1A(u)\,\dd u=\frac h{\sigma\sqrt{2\pi}}\frac1{\theta_*h}$ (integrate the exponential, the factor $1-e^{-\theta_*h}$ cancels), and the map $u\mapsto\{u-m\kappa\}$ preserves Lebesgue measure on the circle, so $\int\Phi=e^{s}\int A$. (3) Only $m=0$ has $\{m\kappa\}=0$.
\end{proof}
\noindent The prefactor is thus a superposition of sawtooth functions rotated by $m\kappa$, weighted by the survival coefficients $b_m$ themselves, rather than a constant or a single sawtooth. The first jump locations and sizes are $u=0$ ($0.414$), $\{\kappa\}=0.585$ ($0.219$), $\{2\kappa\}=0.170$ ($0.173$), $\{3\kappa\}=0.755$ ($0.122$). In particular $Z_r\asymp\rho^rr^{-3/2}$ is the sharp form of the asymptotics: the ratio $Z_r/(\rho^rr^{-3/2})$ oscillates quasi-periodically in $r$, following $\Phi(\{r\kappa\})$, and has no limit. Figure~\ref{fig:prefactor} compares $\Phi$ with data.

\begin{remark}[The local-limit route, and consistency]\label{rem:LLT}
A local limit theorem for $\Ps$ killed at $0$ (for instance \citep{caravenna,vatutinwachtel}), with the harmonic function $V$ of the killed walk (Section~\ref{sec:critical}) and $\widehat V$ of its reversal, gives via \eqref{eq:terminal} the asymptotics $r^{3/2}\rho^{-r}Z_r\approx c_*V(0)\sum_{m\ge0}e^{-\theta_*h(\theta_r+m)}\widehat V(h(\theta_r+m))$. Comparing the jump of this expression at $\theta_r=0$ with Corollary~\ref{cor:prefactor}(3) shows $c_*V(0)\widehat V(0)=h/(\sigma\sqrt{2\pi})$: the Sparre Andersen formula fixes the normalization of such a local limit theorem at the wall, and the dense jumps of $\Phi$ are the jumps of the renewal function $\widehat V$. The proof of Theorem~\ref{thm:prefactor} does not use this remark, which records the compatibility of the two routes.
\end{remark}

%% file: sections/s06_critical.tex
\section{The critical state}\label{sec:critical}
\noindent\textbf{Overview.} Under $\Ps$ the walk $Y_n=y+S_n$ is centered with variance $\sigma^2$ and has exponential moments. The survivor ensemble is this walk \emph{conditioned} on not having gone below $0$ up to a horizon $r$. As $r\to\infty$ the conditioned law of any fixed initial segment is expected to converge to a limiting law, the law of the walk ``conditioned to stay nonnegative forever''; this is a singular conditioning (the event has probability $\to0$), and the standard way to define it is as a Doob $h$-transform by the \emph{positive harmonic function of the killed walk}. Under the limit law the walk is repelled from the wall and, on the diffusive scale, behaves like a three-dimensional Bessel process (the radial part of 3-d Brownian motion; a Bessel process of dimension $3$ started at $0$ leaves $0$ immediately and never returns, which is the continuum picture of a walk repelled by its wall). This limit law is what we call the \emph{critical state}: it is scale-free (no length scale other than $\sqrt n$ appears), it is the fixed point of the diffusive flow, and it is the dynamical counterpart of the fluid phase of Part~I. For a general step distribution the harmonic function is an abstract renewal function; for the geometric Collatz steps it is explicit (Proposition~\ref{prop:V}), thanks to the memorylessness of the geometric law.

\noindent\textbf{In plain terms.} Imagine the centered walk started at the wall and conditioned to survive for a very long time $r$. Near the wall it is pushed upward, because paths that wander near $0$ are likely to die; far from the wall the conditioning is invisible. The conditioned walk therefore looks like a walk with an upward ``entropic repulsion'' from the wall, which at scale $\sqrt j$ is the Bessel process of dimension $3$: the walk is typically at height $\sim\sqrt j$ after $j$ steps, and in the Collatz variables this means $H_j\sim\sqrt j$. The limiting rule for the conditioned walk is determined by a single function, the harmonic function $V$ of the killed walk, which here has the closed form $V(y)=y+\E_yO$. In terms of valuations, at heights near the wall the conditioned kernel makes small valuations more probable than their Haar weight, and far from the wall it returns to the tilted geometric law of mean $\kappa$; the predicted deficit of the mean valuation below $\kappa$ at step $j$ is $\approx0.768/\sqrt j$ (Remark~\ref{rem:drift}).

\subsection{The harmonic function in closed form}
\begin{proposition}[Overshoot and the harmonic function]\label{prop:V}
Let $\tau=\tau_y$ and $O=-Y_\tau$ be the overshoot below $0$ at the exit time, for the walk started at $y\ge0$ under $\Ps$. Then $\tau<\infty$ a.s.\ and:
\begin{enumerate}
\item $h(\kappa-1)<\E_yO\le h\kappa$, and for $0<\lambda<\lambda_0=h^{-1}\log\frac\kappa{\kappa-1}$ the exponential moment is bounded \emph{uniformly in $y$}:
\[
\E_ye^{\lambda O}\le M_O(\lambda):=\frac{\kappa^{-1}e^{\lambda h}}{1-(1-\kappa^{-1})e^{\lambda h}} .
\]
\item $V(y):=y+\E_yO$ is positive and harmonic for the killed walk,
\begin{equation}\label{eq:Vharm}
V(y)=\Es\big[V(y+X);\ y+X\ge0\big]\quad(y\ge0),\qquad y<V(y)\le y+h\kappa .
\end{equation}
\end{enumerate}
\end{proposition}
\begin{proof}
\emph{Why $\tau<\infty$.} A centered nondegenerate random walk oscillates: $\liminf Y_n=-\infty$ a.s. So the walk goes below $0$ in finite time.

\emph{(1) The overshoot is a shifted geometric variable.} Suppose the walk exits at time $n$ from the position $y'=Y_{n-1}\ge0$. The exit condition is $y'+g-ha_n<0$, i.e.\ $a_n>u:=(y'+g)/h$. Note $u>0$. The tilted law of $a_n$ is geometric with success probability $p=\kappa^{-1}$: $\Ps(a>m)=(1-p)^m$ for integers $m\ge0$. \emph{Memorylessness:} conditionally on $a_n>u$, i.e.\ on $a_n\ge\lfloor u\rfloor+1$, the variable $a_n-\lfloor u\rfloor-1$ is again geometric with the same $p$, starting at $0$: $a_n=\lfloor u\rfloor+1+G$ with $\Ps(G=j)=p(1-p)^j$, $j\ge0$, independently of the past. The overshoot is
\[
O=-(y'+g-ha_n)=ha_n-hu=h\big(\lfloor u\rfloor+1-u\big)+hG,
\]
a number in $(0,h]$ plus $hG$. Since $\E G=(1-p)/p=\kappa-1$, we get $h(\kappa-1)<\E[O\mid y']\le h(\kappa-1)+h$. For the exponential moment, $\E e^{\lambda hG}=p/(1-(1-p)e^{\lambda h})$ when $(1-p)e^{\lambda h}<1$, i.e.\ $\lambda<\lambda_0$, and $e^{\lambda(\text{first part})}\le e^{\lambda h}$. These bounds do not depend on $y'$, hence not on $y$.

\emph{(2) Harmonicity: first-step analysis.} Decompose $\E_yO$ according to the first step. If $Y_1<0$ the walk exits at time $1$ with overshoot $-Y_1$. If $Y_1\ge0$ the future overshoot has expectation $\E_{Y_1}O=V(Y_1)-Y_1$, by the Markov property and the definition of $V$. So
\[
\begin{aligned}\E_yO&=\Es[-Y_1;Y_1<0]+\Es\big[V(Y_1)-Y_1;\,Y_1\ge0\big]\\&=-\Es[Y_1]+\Es[V(Y_1);Y_1\ge0]=-y+\Es[V(Y_1);Y_1\ge0],\end{aligned}
\]
where we used $\Es Y_1=y+\Es X=y$ (all terms are finite by (1)). Rearranging, $V(y)=y+\E_yO=\Es[V(Y_1);Y_1\ge0]$. The bounds $y<V(y)\le y+h\kappa$ restate (1).
\end{proof}

\paragraph{Where does $V=y+\E_yO$ come from?} It is the standard martingale correction, and it is worth seeing why. The centered walk $Y_n$ is a martingale, so $\Es_y[Y_{n\wedge\tau}]=y$. Split according to whether the walk has exited by time $n$: $y=\Es_y[Y_\tau;\tau\le n]+\Es_y[Y_n;\tau>n]=-\Es_y[O;\tau\le n]+\Es_y[Y_n;\tau>n]$. Letting $n\to\infty$ gives $\lim_n\Es_y[Y_n;\tau>n]=y+\E_yO=V(y)$. In words: the martingale ``loses'' $\E_yO$ of its mean by dipping below the wall, and the mass that has survived must make up for it; $V(y)$ is the expected height of a surviving walk, which is the natural measure of how much the starting point $y$ is worth. By uniqueness of positive harmonic functions of centered killed walks with finite variance (up to a constant) \citep{bertoindoney,doney}, $V$ is the classical renewal function, normalized by $V(y)/y\to1$. For geometric steps it has a closed form with $\E_yO$ bounded.

\subsection{Exact prefix marginals and the ratio-limit hypothesis}
Define $\mathsf h_n(y)=\Es_y\big[e^{-\theta_*Y_n};\tau>n\big]$, so that, by \eqref{eq:tiltid}, $U_n(y)=\rho^ne^{\theta_*y}\mathsf h_n(y)$. Theorem~\ref{thm:markov} gives an \emph{exact} formula for the prefix marginals of $\mu_r$. Indeed for a surviving prefix $2^{-K_j}=\rho^je^{-\theta_*y_j}\,\Ps(w_j)$ (the likelihood-ratio identity of Proposition~\ref{prop:tilt}(3) at time $j$, with $S_j=y_j$), so inserting into \eqref{eq:prefixmarginal} and canceling $\rho^j,\rho^{r-j},e^{\theta_*y_j}$:
\begin{equation}\label{eq:exactprefix}
\mu_r(w_j)=\Ps(w_j;\ \tau_0>j)\ \frac{\mathsf h_{r-j}(y_j)}{\mathsf h_r(0)} .
\end{equation}
This is exact for every finite $r$ and $j$. The infinite-volume question is therefore the question of the limit, as $r\to\infty$, of the ratio $\mathsf h_{r-j}(y_j)/\mathsf h_r(0)$. In numerator and denominator the terminal height lives on the \emph{same} lattice $h(\theta_r+\Z)$ (because $H_r-H_j-(r-j)g=-h(K_r-K_j)\in h\Z$), which is why the quasi-periodic oscillation of Theorem~\ref{thm:prefactor}, which comes from $\theta_r$, is expected to cancel in the ratio; Hypothesis~\ref{hyp:RL} states this cancellation precisely.
\begin{hypothesis}[Ratio limit, RL]\label{hyp:RL}
For every finite surviving prefix $w_j$ with $y_j=H_j(w_j)$,
\[
\frac{\mathsf h_{r-j}(y_j)}{\mathsf h_r(0)}\longrightarrow\frac{V(y_j)}{V(0)}\qquad(r\to\infty,\ \text{along all }r).
\]
\end{hypothesis}
\noindent\emph{Content of the hypothesis.} $\mathsf h_n(y)$ is the (weighted) probability that a walk started at $y$ survives $n$ steps. The survival probability of a centered walk from height $y$ is, to leading order, proportional to the \emph{value of the starting point}, $V(y)$, times a factor depending on $n$ and the terminal condition but not on $y$; this is the content of the classical asymptotics $\Ps_y(\tau>n)\sim c\,V(y)/\sqrt n$. RL asserts the same factorization for the terminal-weighted survival, including the lattice offset. It would follow from the lattice local limit theorem for killed walks in the form $r^{3/2}\Ps(\tau_y>r,\,Y_r=z)\to c_*V(y)\widehat V(z)$, uniform for $y,z$ in compacts and $z-y-rg\in h\Z$ \citep{caravenna,vatutinwachtel}, together with a uniform bound $\le C(1+y)(1+z)r^{-3/2}$ to control the tail in the terminal sum (the sum over $m$ in \eqref{eq:terminal} converges geometrically): in the ratio, $\sum_me^{-\theta_*h(\theta_r+m)}\widehat V(h(\theta_r+m))$ cancels, and what remains is $V(y_j)/V(0)$. The normalizations of the quoted local limit theorems are to be matched with the lattice setting used here (Remark~\ref{rem:LLT} shows that the constants are consistent with Corollary~\ref{cor:prefactor}); the ratio limit is therefore formulated as an explicit hypothesis, and it is the only input of Theorem~\ref{thm:critical} beyond the results proved above.

\begin{theorem}[Critical state, conditional on RL]\label{thm:critical}
Assume Hypothesis~\ref{hyp:RL}.
\begin{enumerate}
\item For every fixed surviving prefix $w_j$, $\mu_r(w_j)\to\nu(w_j):=\Ps(w_j;\tau_0>j)\,V(y_j)/V(0)$ as $r\to\infty$ along \emph{all} $r$ (not only along subsequences with fixed $\theta_r$).
\item These limits are consistent and define a probability measure $\nu$ on infinite valuation sequences: the Doob $h$-transform of the centered tilted walk by $V$, with kernel $\nu(a_{j+1}=a\mid w_j)=\Ps(a)\,\mathbf 1\{y_j+g-ha\ge0\}\,V(y_j+g-ha)/V(y_j)$.
\item Under $\nu$, $\big(H_{\lfloor nt\rfloor}/(\sigma\sqrt n)\big)_{t\ge0}$ converges in law to a Bessel process of dimension $3$ started at $0$.
\end{enumerate}
\end{theorem}
\begin{proof}
(1) is \eqref{eq:exactprefix} together with RL. (2) The kernel is a probability kernel because $V$ is harmonic: $\sum_a\Ps(a)\mathbf 1\{y+g-ha\ge0\}V(y+g-ha)=\Es[V(y+X);y+X\ge0]=V(y)$ by \eqref{eq:Vharm}. Consequently $\sum_a\nu(w_ja)=\nu(w_j)$ and $\nu(\emptyset)=1$, so the $\nu(w_j)$ are the finite-dimensional marginals of a probability measure on infinite sequences (Kolmogorov). (3) By (2) and the uniqueness of $V$, $\nu$ is the walk conditioned to stay nonnegative in the sense of Bertoin--Doney \citep{bertoindoney}, and the invariance principle for such walks \citep{iglehart,bolthausen,caravennachaumont} gives the Bessel-$3$ limit.
\end{proof}
\noindent The point of (1) is that the terminal oscillation of Theorem~\ref{thm:prefactor} cancels exactly in conditional probabilities. The state $\nu$ does not depend on the arithmetic of $\kappa$; the arithmetic of $\kappa$ appears only in the prefactor $\Phi(\theta_r)$. This is the form that the fluid phase of Part~I takes at the level of the state: Haar-typical histories conditioned to survive look, in the bulk, like a centered walk conditioned to stay positive, with pressure $F(1)$ per step as the price of the wall.

\begin{remark}[Predicted drift, with the derivation]\label{rem:drift}
Under $\nu$, for large $y$ the indicator $\mathbf 1\{y+X\ge0\}$ is $1$ up to an exponentially small error, and $V(y+X)=y+X+\E_{y+X}O$. If $\E_{y}O\to c$ as $y\to\infty$ (this is the convergence of the overshoot law as the starting height grows, that is, the equidistribution of the exit phase), then
\[
\begin{aligned}\E_\nu[X_{j+1}\mid y_j=y]&=\frac{\Es[X\,V(y+X);\,y+X\ge0]}{V(y)}\approx\frac{\Es[X(y+c+X)]}{y+c}\\&=\frac{(y+c)\Es X+\Es X^2}{y+c}=\frac{\sigma^2}{y+c}\approx\frac{\sigma^2}y .\end{aligned}
\]
Since $a=(g-X)/h$ and $\Es a=\kappa$, this gives $\E_\nu[a_{j+1}-\kappa\mid y_j=y]\approx-\sigma^2/(hy)$: the walk is pushed up from the wall by an inverse-height drift, the signature of a Bessel process of dimension $3$ ($\dd R=\dd B+R^{-1}\dd t$). With the Bessel-$3$ law, $y_j\approx\sigma\sqrt j\,R_1$ with $R_1$ the norm of a standard $3$-d Gaussian, and $\E[1/R_1]=\sqrt{2/\pi}$, whence
\begin{equation}\label{eq:driftpred}
\sqrt j\,\big(\E_\nu a_{j+1}-\kappa\big)\longrightarrow-\frac{\sigma}{h}\sqrt{\frac2\pi}\approx-0.7683,
\end{equation}
if the first moment of $1/y_j$ converges to its Bessel value (a uniform integrability condition near the wall). The same computation gives $\E_\nu H_j/(\sigma\sqrt j)\to2\sqrt{2/\pi}=1.5958$. We compare \eqref{eq:driftpred} with exact numerics in Section~\ref{sec:numerics}.
\end{remark}

\begin{remark}[Composition and the logarithmic free-energy defect]\label{rem:composition}
Since $U_s(y)\ge U_s(0)$ for $y\ge0$ (a higher start survives at least as long), \eqref{eq:composition} with $y=0$ gives $Z_{r+s}(1,0)=\E[\mathbf 1\{\tau_0>r\}U_s(H_r)]\ge Z_rZ_s$: the survivor partition function is supermultiplicative, and the multiplicative defect is exactly $Z_{r+s}/(Z_rZ_s)=\E_{\mu_r}[U_s(H_r)]/U_s(0)$. By Theorem~\ref{thm:prefactor}, $Z_r\approx\rho^rr^{-3/2}\Phi(\theta_r)$, so the extensive parts $\rho^{r+s}$ cancel and
\[
\log\frac{Z_{r+s}}{Z_rZ_s}=\frac32\log\frac{rs}{r+s}+\log\frac{\Phi(\theta_{r+s})}{\Phi(\theta_r)\Phi(\theta_s)}+o(1)\qquad(r,s\to\infty).
\]
This is the analogue, at the critical state, of the hard-compatibility corrections of the work identities of Part~I (Section~9): the cost of joining two survivor blocks is not extensive but \emph{logarithmic} with universal coefficient $3/2$ (the boundary exponent of the wall), plus a bounded oscillating phase term. The coefficient $3/2$ is the one place in the formalism where a ``scaling dimension'' appears.
\end{remark}

%% file: sections/s07_numerics.tex
\section{Numerical tests}\label{sec:numerics}
All computations below are reproducible with the code in the electronic appendix (Appendix~\ref{app:code}). The section compares exact ensemble computations and deterministic integer data with the predictions of Sections~\ref{sec:flow}--\ref{sec:critical}. Error bars for the sieve data are the Poisson yardstick $1/\sqrt{\text{count}}$, which sets the scale of the comparison.

\noindent\textbf{Four experiments.} The section is organized as four experiments, each testing one theorem or hypothesis. (1) The Sparre Andersen recursion and the prefactor $\Phi$ (Theorems~\ref{thm:SAclassical} and~\ref{thm:prefactor}) are compared with a direct dynamic programme for $Z_r$. (2) The conditioned drift predicted from the critical state (Theorem~\ref{thm:critical}) is compared with the exact kernel \eqref{eq:kernel}. (3) The ensemble survival density is compared with a sieve of the actual odd integers up to $2^{34}$, which is the experiment that probes the integers. (4) The records of the stopping time $\sg(n)/\ln n$ are tabulated as a descriptive statistic of the integers. Experiments (1) and (2) concern exact quantities of the ensemble and have no statistical error; experiments (3) and (4) are about integers, where the natural yardstick is the Poisson fluctuation.

\subsection{Exactness checks and the prefactor}
\begin{figure}[ht]
\centering
\includegraphics[width=\textwidth]{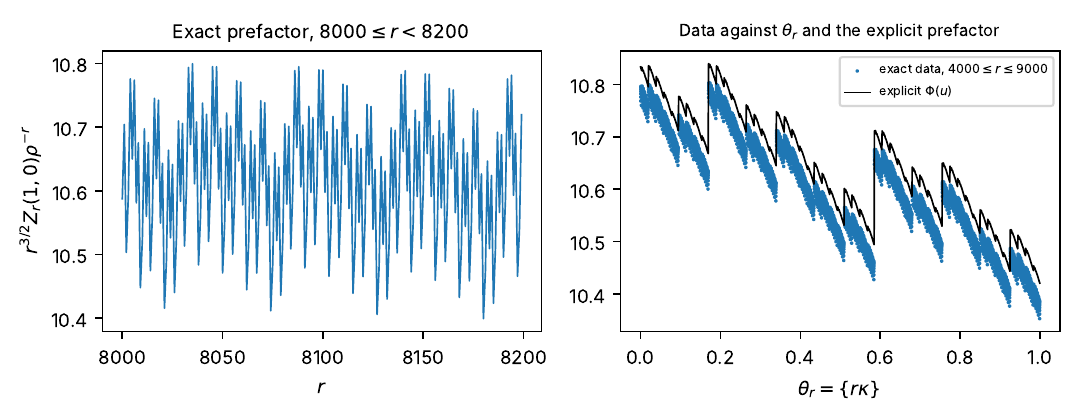}
\caption{Left: $r^{3/2}\rho^{-r}Z_r(1,0)$ for $8000\le r<8200$ (rapid quasi-periodic oscillation). Right: the same quantity for $4000\le r\le9000$ against $\theta_r=\{r\kappa\}$ (points) and the explicit prefactor $\Phi$ of \eqref{eq:Phi} (line). The visible small steps of $\Phi$ at $\{m\kappa\}$ are the dense discontinuities of Corollary~\ref{cor:prefactor}.}\label{fig:prefactor}
\end{figure}

We computed $Z_r(1,0)$ in double precision by the forward recursion on $(j,K)$ with weights $2^{-a}$, up to $r=12\,000$. For $r\le12$ the values agree with brute-force enumeration ($|\Om_r|=30,476,8045$ at $r=6,9,12$; $Z_{12}=0.0521240234375$). Three further checks:
\begin{enumerate}
\item \emph{Sparre Andersen.} The coefficients $b_r$ computed from the negative-binomial distribution functions through \eqref{eq:SA} agree with $\rho^{-r}Z_r(1,0)$ from the dynamic programme with maximum relative error $4.4\times10^{-13}$ over $r\le12\,000$.
\item \emph{Lemma~\ref{lem:cr}.} $r^{3/2}c_r$ against $A(\{r\kappa\})$: $1.273$ vs $1.361$ ($r=100$), $1.1706$ vs $1.1813$ ($1000$), $1.2342$ vs $1.2363$ ($5000$), $1.3380$ vs $1.3389$ ($12000$).
\item \emph{Theorem~\ref{thm:prefactor}.} With $b_m$ the exact coefficients for $m\le12\,000$ (and the tail approximated by $10.644\,m^{-3/2}$ times the phase-average of $A$), $\Phi(\{r\kappa\})$ reproduces $q_r:=r^{3/2}\rho^{-r}Z_r(1,0)$ for $r\in[6000,12000]$ with rms error $0.035$, of which $0.03$ is a constant offset (the $O(r^{-1/2})$ finite-size correction plus the tail approximation); after removing the offset the rms error is $0.0069$ and the maximum $0.015$, against an oscillation of peak-to-peak size $\approx0.4$ (Figure~\ref{fig:prefactor}).
\end{enumerate}
\begin{table}[ht]
\centering\small
\begin{tabular}{rrrrr}
$r$ & 500 & 1000 & 2000 & 4000\\ \hline
$q_r$ & 10.04 & 10.19 & 10.38 & 10.49
\end{tabular}
\caption{Window-averaged survival prefactor. Fit $q=C+D/r$ over $r\in[400,12000]$: $C=10.644$, $D=-279.5$, maximum residual $0.012$; the fit $C+D/\sqrt r$ is worse (maximum residual $0.095$). The fitted $C$ agrees with the exact mean $e^s/(\theta_*\sigma\sqrt{2\pi})\approx10.65$ of Corollary~\ref{cor:prefactor}. A free power law $r^{-\alpha}$ on windows gives $\alpha=1.4830$ ($r\in[500,3300]$), $1.4946$ ($[3500,6300]$), $1.4972$ ($[6500,11700]$).}\label{tab:n1}
\end{table}
The oscillation is a function of $\theta_r$ alone: comparing $r$ and $r+665$ ($\{665\kappa\}=6.3\times10^{-5}$), the relative differences of $q_r$ are $2.4\times10^{-2}$ ($r=600$), $1.1\times10^{-2}$ (1000), $3.5\times10^{-3}$ (2000), $6.4\times10^{-4}$ (5000), $1.3\times10^{-4}$ (11000). A binned profile for $r\in[6000,12000)$ over ten bins of $\theta_r$ is
\[
\begin{aligned}
&10.752,\ 10.721,\ 10.723,\ 10.668,\ 10.584,\\
&10.541,\ 10.614,\ 10.567,\ 10.511,\ 10.441.
\end{aligned}
\]
The binned jump at $\theta=0$, $10.758-10.364=0.394$, is $5\%$ below the exact $h/(\sigma\sqrt{2\pi})=0.4143$; this is within the finite-size offset above. The small up-step between the bins $[0.5,0.6)$ and $[0.6,0.7)$ is the jump of size $0.219$ at $\{\kappa\}=0.585$ predicted by the $m=1$ term of \eqref{eq:Phi}. The first version of this paper had a single sawtooth with only the $m=0$ jump; the data above are what the extra terms explain.

\paragraph{Entrance law.} As in Theorem~\ref{thm:critical}(1), the early part of the history is independent of $\theta_r$: $\mu_R(a_1=a_2=1)=0.840155$ for horizons $R=3000,\dots,3012$ with spread $5.2\times10^{-7}$ ($a_1=1$ always, since $\Om_1=\{1\}$).

\subsection{The conditioned walk against Bessel-3}
Using the exact kernel \eqref{eq:kernel} we computed exact moments of $y_j$ under $\mu_R$ by backward recursion started at the wall, with normalization at the wall and clipping of far states at $10^{250}$. Error control: changing the clip level to $10^{300}$ and the truncation of the $a$-sum from $80$ to $200$ changes no digit shown; the \emph{horizon} $R$ matters. Table~\ref{tab:n2} shows $j=400$ at $R=20\,000,40\,000,60\,000$, where the changes are consistent with an error $\propto1/R$, and the extrapolation $R\to\infty$ by that rule.
\begin{table}[ht]
\centering\small
\begin{tabular}{lccc}
 & $\E z$ & $\E z^2$ & $\sqrt j(\E a_{j+1}-\kappa)$\\ \hline
$j=400$, $R=20\,000$ & 1.4952 & 2.6258 & $-0.7450$\\
$j=400$, $R=40\,000$ & 1.5021 & 2.6499 & $-0.7557$\\
$j=400$, $R=60\,000$ & 1.5044 & 2.6580 & $-0.7592$\\
$j=400$, $R\to\infty$ (extrap.) & 1.509 & & $-0.766$\\ \hline
$j=100$, $R=60\,000$ / extrap. & 1.4259 & 2.3789 & $-0.7568$ / $-0.758$\\
$j=200$, $R=60\,000$ / extrap. & 1.4723 & 2.5419 & $-0.7609$ / $-0.764$\\
Bessel-3 targets & 1.5958 & 3 & $-0.7683$
\end{tabular}
\caption{Conditioned moments with $z=y_j/(\sigma\sqrt j)$, $\sigma=0.6674$. Extrapolations assume an error proportional to $1/R$, supported by the three horizons at $j=400$ (successive differences $0.0107,0.0035$ against the predicted ratio $3:1$); they are not certified.}\label{tab:n2}
\end{table}
The extrapolated drift approaches the prediction \eqref{eq:driftpred} ($1.3\%$, $0.5\%$, $0.3\%$ below it at $j=100,200,400$), while $\E z$ and $\E z^2$ approach the Maxwell values slowly, consistent with an $O(1)$ shift of the wall by about $\E_yO\in(0.40,1.10)$.

\subsection{Integer sieve to \texorpdfstring{$2^{34}$}{2 to the 34th}}
For $\sg(n)=\min\{j:H_j(n)<0\}$ (first multiplicative failure of the $n$-orbit, i.e.\ $K_j\ge b_j$) we computed $\sg(n)$ for the first $M=2^{L}$ odd integers, $L=24,28,32,34$, with exact $128$-bit arithmetic, and compared the survivor density $\#\{n:\sg(n)>r\}/M$ with the exact $Z_r(1,0)$. Sanity checks: $r=1$ gives exactly $M/2$ and $r=2$ gives $3/8$. Table~\ref{tab:sieve} gives $R_r=(\#/M)/Z_r(1,0)$ at $M=2^{34}$ ($\ln M=23.57$).
\begin{table}[ht]
\centering\small
\begin{tabular}{rrrrrrrrr}
$r$ & $\le25$ & 40 & 60 & 80 & 100 & 120 & 150 & 180\\ \hline
$R_r$ & 1.0000 & 1.0003 & 1.0008 & 0.9985 & 0.9995 & 1.0052 & 0.9981 & 1.0289
\end{tabular}
\caption{Ratio of the observed survivor density to $Z_r(1,0)$ at $M=2^{34}$. Beyond: $r=200$: $1.1926$ (count 1118); $250$: $1.1894$ (count 54); $300$: $5.45$ (count 12, against $2.2$ expected).}\label{tab:sieve}
\end{table}
\begin{figure}[ht]
\centering
\includegraphics[width=.7\textwidth]{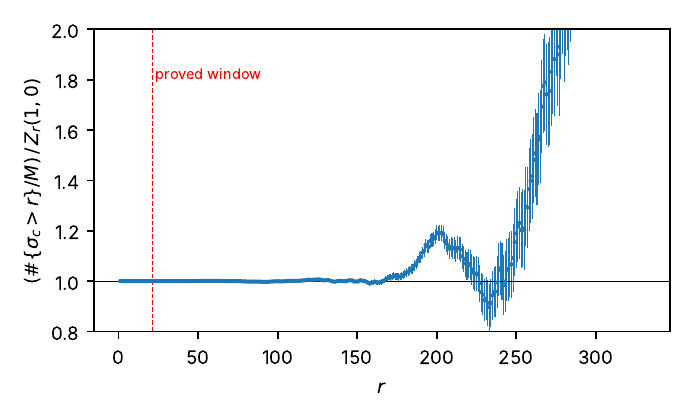}
\caption{$R_r$ at $M=2^{34}$. The error bars are $1/\sqrt{\text{count}}$, a \emph{yardstick} for the size of fluctuations if the survivor integers were independent samples, not a confidence interval for a deterministic count. The dashed line is the proved window $r<0.91\ln M$ of the Haar transfer.}\label{fig:sieve}
\end{figure}
The ensemble predicts the integer survivor density to within $0.6\%$ for $r\le150\approx6.4\ln M$, far beyond the proved window $r<0.91\ln M\approx21.4$ (where $3^r/M<1$). At $r=200$ the excess is about $5.9$ times the $1/\sqrt{\text{count}}$ yardstick, and at $r=300$ it is large; beyond this range the integers carry a survivor excess that the ensemble does not capture (clustering of integers inside preimage trees of survivor classes \citep{applegatetrees} is a natural mechanism and can be tested at smaller $M$). The last $r$ with $|R_r-1|<5\%$ and counts $\ge1000$ satisfies $r^*/\ln M=4.5,6.5,8.0,7.9$ for $L=24,28,32,34$, limited by the count floor.

The meaning of the agreement is precise. By the cylinder structure of \citep{paper1}, the integers $n\le M$ following a survivor word $w$ form one residue class modulo $2^{K(w)+1}$ with least positive representative $\beta_w$; once $2^{K(w)}>M$ each class contains at most one integer and the sieve count is $\sum_{w\in\Om_r}\mathbf 1\{\beta_w\le M\}$. The data say that these indicators behave in aggregate as if the $\beta_w$ were uniform on $[1,2^{K(w)}]$, at $0.1\%$ precision for $r$ up to $\approx150$.

\subsection{Records of the stopping time}
\begin{table}[ht]
\centering\small
\begin{tabular}{lrr}
range of odd $n$ & $\max\sg(n)/\ln n$ & attained at\\ \hline
$n<2^{25}$ & 11.2263 & $n=27$ ($\sg=37$)\\
$n<2^{32}$ & 13.1885 & $n=63\,728\,127$ ($\sg=237$)
\end{tabular}
\caption{Largest ratio over odd $n\ge3$.}\label{tab:records}
\end{table}
Largest stopping times: $\sg=85$ ($n=35655$), $141$ ($1126015$), $188$ ($26716671$), $249$ ($217740015$), $282$ ($2788008987$). The maximum of $\sg(n)/\ln n$ is therefore $\approx13.19$ for all odd $n<2^{32}$.

%% file: sections/s08_denominator.tex
\section{The denominator potential at the critical state}\label{sec:denominator}
\noindent\textbf{Overview.} In Part~I the reduced denominator $D_w=G_w/d_w$ of the fixed point of the affine block is the observable that separates the \emph{arithmetic} ensemble from a mere random walk. At $t=0$ it carries no weight, but it is what links histories to integers (Theorem~11.1 there) and it is the quantity in the necessary condition for divergence (Theorem~11.2). In this section we express it through the critical walk. Everything here is an \emph{exact identity} or a short inequality; the only probabilistic input (Section~\ref{sec:stability}) is separated out.

\noindent\textbf{In plain terms.} Let $n$ be an odd integer whose orbit follows the word $w$. The block $B_w$ sends $n$ to $x_r=T^r(n)$, and it has a rational fixed point $x^\circ$ with denominator $D_w$. Part~I shows that for an orbit to diverge, the quantity $E_w=hK_r-\log D_w$ cannot exceed $o(r)$ from above ($\limsup E_r/r\le0$). The identity \eqref{eq:Er} below splits $E_w$ into three explicit pieces: the negative height $-H_r$, a \emph{translation term} $-\log(1-e^{-H_r})$ that is positive and decays once $H_r$ is large, and the arithmetic quantity $\log d_w$. At the critical state $H_r$ grows like $\sqrt r$, so that the first two pieces are $o(r)$ and the whole question is carried by $\log d_w$. Two small examples show what $d_w$ looks like. For $w=(1,1)$ one has $G_w=|9-4|=5$, $C_w=5$, hence $d_w=5$ and $D_w=1$: the block $x\mapsto(9x+5)/4$ has the integer fixed point $-1$ (the trivial negative cycle, $-1\mapsto(3(-1)+1)/2=-1$), and the same holds for every word $(1,\dots,1)$. For $w=(1,1,1,1,1,4)$ one has $G_w=217=7\cdot31$, $C_w=665=5\cdot7\cdot19$, so $d_w=7$ and $D_w=31$; this is an instance of the modular phenomena of Section~\ref{sec:stability}.

\medskip\noindent\textbf{Recalled definitions} (Definition~\ref{def:blocks} and Section~\ref{sec:ensemble}). For a word $w=(a_1,\dots,a_r)$ the odd-to-odd Collatz block is $x\mapsto(3^rx+C_w)/2^{K}$ where $K=K_r$ and the integer $C_w$ is generated by $C_0=0$, $C_{j+1}=3C_j+2^{K_j}$ (one step $x\mapsto(3x+1)/2^{a}$ transforms $(3^jx+C_j)/2^{K_j}$ into $(3^{j+1}x+3C_j+2^{K_j})/2^{K_{j+1}}$). Explicitly $C_w=\sum_{i=1}^r3^{r-i}2^{K_{i-1}}$. We write $A=3^r$, $B=2^K$, $G_w=|A-B|$, $d_w=\gcd(G_w,C_w)$, $D_w=G_w/d_w$. The block has the rational fixed point $x^\circ=C_w/(B-A)$ whose reduced denominator is $D_w$.

\subsection{An exact identity}
\begin{proposition}[Logarithmic denominator]\label{prop:B1}
For a word $w$ of length $r$ with $H_r>0$,
\begin{equation}\label{eq:B1}
\log G_w=rg+\log\big(1-e^{-H_r}\big),\qquad\log D_w=rg+\log\big(1-e^{-H_r}\big)-\log d_w,
\end{equation}
and consequently the \emph{escape observable} of Part~I is
\begin{equation}\label{eq:Er}
E_w:=hK_r-\log D_w=-H_r-\log\big(1-e^{-H_r}\big)+\log d_w .
\end{equation}
\end{proposition}
\begin{proof}
$H_r>0$ means $2^K<3^r$, so $G_w=3^r-2^K=3^r(1-2^K/3^r)=3^r(1-e^{-H_r})$, because $2^K/3^r=e^{-(rg-hK)}=e^{-H_r}$. Taking logarithms gives the first formula. Then $\log D=\log G-\log d$. Finally $hK=rg-H_r$ (definition of $H_r$), and $E_w=hK-\log D=rg-H_r-rg-\log(1-e^{-H_r})+\log d$.
\end{proof}
At the critical state $H_r$ is of order $\sigma\sqrt r$ (Theorem~\ref{thm:critical}(3)), so $e^{-H_r}$ is negligible and
\begin{equation}\label{eq:Ecritical}
E_w=-H_r+\log d_w+o(1)\qquad\text{whenever }H_r\to\infty.
\end{equation}
Thus $E_w/r\to0$ if and only if $\log d_w=o(r)$: at $\nu$ the escape observable of \citep{paper1} is of order $\sqrt r$, and its sign is decided by the competition between $-H_r$ and the arithmetic quantity $\log d_w$. Section~\ref{sec:stability} analyses $\log d_w$.

\subsection{A sharpened escape inequality}
Let $n$ be an odd positive integer, $x_i=T^i(n)$ its odd-to-odd orbit ($x_{i+1}=(3x_i+1)/2^{a_{i+1}}$ with $a_{i+1}=v_2(3x_i+1)$), $w$ the length-$r$ valuation word, and
\[
S'_r=\sum_{i=0}^{r-1}\log\Big(1+\frac1{3x_i}\Big).
\]
\begin{theorem}[Sharpened escape inequality]\label{thm:B2}
Let $n$ be odd and suppose $H_r(w)>0$. Then $x_r=n\,e^{H_r+S'_r}>n$, the common divisor $d_w$ divides $x_r-n$, and
\begin{equation}\label{eq:B2}
\log d_w\le\log\frac{x_r-n}2,\qquad E_w<\log\frac n2+S'_r-\log\big(1-e^{-H_r}\big).
\end{equation}
\end{theorem}
\begin{proof}
\emph{Outline.} The orbit value $x_r$ is a rational function of $n$ whose numerator and denominator are $3^rn+C_w$ and $2^K$; an integer relation then forces any common factor of $3^r-2^K$ and $C_w$ to divide the displacement $x_r-n$, and an odd divisor of an even number is at most half of it.

\emph{Step 1 (size of $x_r$).} From $x_{i+1}=3x_i(1+\frac1{3x_i})/2^{a_{i+1}}$ we get $\log x_{i+1}-\log x_i=g-ha_{i+1}+\log(1+\frac1{3x_i})$. Summing over $i<r$ gives $\log(x_r/n)=H_r+S'_r$. Since $H_r>0$ and $S'_r>0$, $x_r>n$.

\emph{Step 2 (the integer identity).} By the recursion for $C_j$ and induction on $j$ (shown above), $x_r=(An+C)/B$ with $A=3^r$, $B=2^K$, $C=C_w$. Hence $Bx_r=An+C$ and, subtracting $Bn$,
\begin{equation}\label{eq:disp}
B\,(x_r-n)=C+(A-B)\,n .
\end{equation}
\emph{Step 3 ($d\mid x_r-n$).} Since $d_w\mid C$ and $d_w\mid A-B$ (as $d_w\mid G_w=|A-B|$), the right side of \eqref{eq:disp} is divisible by $d_w$, so $d_w\mid B(x_r-n)$. Now $\gcd(d_w,B)=1$: a common prime factor would have to be $2$ (as $B=2^K$), but $A-B=3^r-2^K$ is odd (here $K\ge r\ge1$), so $d_w$ is odd. A divisor coprime to $B$ divides $x_r-n$.

\emph{Step 4 (halving).} $x_r$ and $n$ are odd, so $x_r-n$ is even and positive, while $d_w$ is odd and divides it. An odd number dividing $2k$ divides $k$ (Bezout: $d$ odd means $d=2t+1$ and $k=dk-t(2k)$), so $d_w\mid(x_r-n)/2$ and $d_w\le(x_r-n)/2<x_r/2$.

\emph{Step 5 (the observable).} Taking logarithms in Step~4 and using Step~1, $\log d_w<\log\frac{x_r}2=\log\frac n2+H_r+S'_r$. Insert this into \eqref{eq:Er}: the terms $-H_r$ and $+H_r$ cancel exactly, giving \eqref{eq:B2}.
\end{proof}
The Lean module \texttt{CollatzCritical/Displacement.lean} contains Steps 3 and 4 as stand-alone lemmas over $\Z$ (the integer identity \eqref{eq:disp} is their hypothesis), and \texttt{CollatzCritical/GapIdentity.lean} contains Proposition~\ref{prop:B1} and Step~5.

\begin{corollary}[The escape condition on surviving orbits]\label{cor:marginal}
Let $n$ be odd with $H_j>0$ for every $j\ge1$ (the orbit never leaves the survivor set). Then the orbit is not eventually periodic, $x_i\to\infty$, $S'_r=o(r)$, and
\[
E_r=hK_r-\log D_r<\log\frac n2+S'_r+C'\log(r+2),\qquad\text{hence}\qquad\limsup_{r\to\infty}\frac{E_r}{r}\le0 .
\]
\end{corollary}
\begin{proof}
\emph{Not eventually periodic.} Suppose $x_{i+p}=x_i$ for all $i\ge i_0$. Over one period the block maps $x=x_{i_0}$ to itself: $(3^px+C)/2^{K_p}=x$ with $C>0$, hence $2^{K_p}x=3^px+C>3^px$, i.e.\ $2^{K_p}>3^p$, i.e.\ the height increment over a period, $pg-hK_p$, is negative. Then $H_{j+p}-H_j<0$ for all $j\ge i_0$, so $H_j\to-\infty$, contradicting $H_j>0$.

\emph{$x_i\to\infty$ and $S'_r=o(r)$.} If $x_i=x_j$ for some $i<j$ the orbit would be eventually periodic (the map is deterministic), so all $x_i$ are distinct. Only finitely many distinct positive integers lie below any bound, so $x_i\to\infty$. Then $\log(1+1/(3x_i))\le1/(3x_i)\to0$ and the Ces\`aro mean of these terms tends to $0$: $S'_r=o(r)$.

\emph{The logarithm.} By the logarithmic-form gap (Matveev \citep{matveev}; Lemma~5.1 of \citep{paper1}), $H_r=h|r\kappa-K_r|\ge c(r+1)^{-C}$. Since $e^{H}\ge1+H$, $1-e^{-H}\ge H/(1+H)$ and $-\log(1-e^{-H_r})\le\log(1+1/H_r)\le C'\log(r+2)$. Apply \eqref{eq:B2}.
\end{proof}
\noindent The corollary is an \emph{upper} bound on $E_r$ only; it is the statement $\limsup E_r/r\le0$ of Theorem~11.2 of \citep{paper1}, proved here for surviving orbits by a different route; the identity \eqref{eq:Er} contains the two-sided information.
\begin{remark}[Mechanism]\label{rem:tautology}
The upper bound comes from the single divisibility $d_w\mid x_r-n$. Consequently, along an orbit that remains in the survivor set, the divergence condition of \citep{paper1} is implied by survival together with the logarithmic-form gap. Any further constraint on such orbits is carried by the structure of $d_w$ as a function of the word (Section~\ref{sec:stability}) rather than by the size of $D_w$, which singles out $d_w$ as the arithmetic quantity to be controlled.
\end{remark}

%% file: sections/s09_stability.tex
\section{Stability under the arithmetic perturbation}\label{sec:stability}
\noindent\textbf{Overview.} The exact flow of Section~\ref{sec:flow} is \emph{blind} to the arithmetic of the affine blocks: it sees only the valuations. Arithmetic enters through two objects in \eqref{eq:Er}: the translation term $-\log(1-e^{-H_r})$, and the common divisor $\log d_w$. In the language of the renormalization group the question is whether these are \emph{irrelevant} perturbations of the fixed point $\nu$ (they die out under the flow and leave the fixed-point statistics unchanged) or \emph{relevant} ones (they grow and change the phase). We show that the first is irrelevant and that the second is constrained by exact arithmetic selection rules; Conjecture~\ref{conj:C2} asserts that the second is irrelevant as well, and is supported by the exact computations below.

\noindent\textbf{In plain terms.} The exact flow knows only the valuations $a_i$, whereas the integers $C_w$ and $G_w$ of the affine blocks are arithmetic objects built from the same valuations. The identity \eqref{eq:Er} isolates two places where arithmetic can matter: the translation term, which is large only if the walk is close to the wall at time $r$, and the common divisor $d_w$. The first is controlled by the Green function of the walk, that is, by how long a typical path spends near the wall; the argument takes a few lines because the geometric law is memoryless. The second requires a different idea: ``$m$ divides $d_w$'' is a statement that the block, read modulo $m$, is the identity map. Hence $\E\log d_w$ is a sum over moduli $m$ of the probabilities that a random block is the identity modulo $m$. The affine group on $\Z/m\Z$ is finite, and these probabilities can be computed exactly by dynamic programming, which is what Section~\ref{sec:numerics} and Table~\ref{tab:mod} report.

\subsection{The translation term is irrelevant}
\noindent\textbf{Outline.} We must show that $e^{-H_n}$ is summable along a typical critical history, so that $H_r\to\infty$ and $-\log(1-e^{-H_r})\to0$. The tool is an \emph{exponential martingale}, which converts the Green function (expected total time spent near the wall) into a bound by the exponential moment of the overshoot that we already control (Proposition~\ref{prop:V}).
\begin{proposition}[Irrelevance of the translation term]\label{prop:translation}
Let $\nu$ be the Doob transform of Theorem~\ref{thm:critical}(2); its definition needs only Proposition~\ref{prop:V}, not RL. Then $\E_\nu\sum_{n\ge0}e^{-H_n}<\infty$. Consequently $H_r\to\infty$ $\nu$-a.s., $C_w/3^r=\frac13\sum_{i<r}e^{-H_i}$ is bounded by an a.s.\ finite random variable, and
\[
E_w+H_r-\log d_w=-\log\big(1-e^{-H_r}\big)\longrightarrow0\qquad\nu\text{-a.s.}
\]
\end{proposition}
\begin{proof}
\emph{Step 1 (an exponential martingale).} Fix $0<\lambda<\min(1,\lambda_0)$ and put $W_j=e^{-\lambda Y_j}$ for the walk $Y_j=S_j$ started at $0$ under $\Ps$, and $M_\lambda=\Es e^{-\lambda X}$. This is finite since $\lambda<\lambda_0$ (Proposition~\ref{prop:tilt}(3)), and $M_\lambda>1$ by Jensen's inequality, because $\Es X=0$ and $X$ is non-degenerate ($e^{-\lambda x}$ is strictly convex). Since the increment $X_{j+1}$ is independent of $\mathcal F_j$, $\Es[W_{j+1}\mid\mathcal F_j]=M_\lambda W_j$.

\emph{Step 2 (an identity for the stopped process).} Let $\tau=\tau_0$. The event $\{\tau>j\}$ lies in $\mathcal F_j$ and $W_{(j+1)\wedge\tau}-W_{j\wedge\tau}=\mathbf 1\{\tau>j\}(W_{j+1}-W_j)$. Taking expectations and conditioning on $\mathcal F_j$, $\Es[W_{(j+1)\wedge\tau}]-\Es[W_{j\wedge\tau}]=(M_\lambda-1)\Es[W_j;\tau>j]$. Summing over $j<n$,
\[
\Es\big[W_{n\wedge\tau}\big]-1=(M_\lambda-1)\sum_{j<n}\Es\big[e^{-\lambda Y_j};\tau>j\big].
\]
\emph{Step 3 (bounding the left side uniformly in $n$).} On $\{\tau\le n\}$, $W_{n\wedge\tau}=e^{-\lambda Y_\tau}=e^{\lambda O}\ge1$; on $\{\tau>n\}$, $Y_n\ge0$ so $W_n\le1\le e^{\lambda O}$. Hence $\Es W_{n\wedge\tau}\le\Es e^{\lambda O}\le M_O(\lambda)$ by Proposition~\ref{prop:V}(1) (here $\tau<\infty$ a.s.\ is used). Letting $n\to\infty$,
\begin{equation}\label{eq:green}
\sum_{n\ge0}\Es\big[e^{-\lambda S_n};\ \tau_0>n\big]\le\frac{M_O(\lambda)}{M_\lambda-1}<\infty .
\end{equation}
\emph{Step 4 (transfer to $\nu$).} By the definition of the Doob transform, $\E_\nu f(H_n)=\Es[f(S_n)V(S_n);\tau_0>n]/V(0)$. Using $V(z)\le z+h\kappa$, $e^{-z}V(z)\le C_\lambda e^{-\lambda z}$ with $C_\lambda=\sup_{z\ge0}(z+h\kappa)e^{-(1-\lambda)z}<\infty$. By \eqref{eq:green}, $\E_\nu\sum_ne^{-H_n}\le C_\lambda M_O(\lambda)/(V(0)(M_\lambda-1))<\infty$. A nonnegative random variable with finite mean is a.s.\ finite, so the series converges and $e^{-H_n}\to0$. Finally $C_w/3^r=\sum_{i=1}^r3^{-i}2^{K_{i-1}}=\frac13\sum_{j=0}^{r-1}e^{-H_j}$ (as $2^{K_j}/3^j=e^{-H_j}$), and the last display is \eqref{eq:Er}.
\end{proof}
\noindent The argument uses only the memorylessness of the geometric law and the exponential moment of the overshoot; no separate Green-function assumption is needed. Hence, under $\nu$,
\begin{equation}\label{eq:Efinal}
E_w=-H_r+\log d_w+o(1),\qquad H_r\asymp\sigma\sqrt r,
\end{equation}
and all of the arithmetic perturbation is carried by $\log d_w$.

\subsection{The common divisor: an identity, a selection rule, a conjecture}
\noindent\textbf{Setting.} For a modulus $m$ coprime to $6$, let $F_w$ be the affine map $x\mapsto2^{-K}(3^rx+C_w)$ on $\Z/m\Z$. It is well defined because $2$ is invertible mod $m$, and it is the composition of the maps $x\mapsto2^{-a_i}(3x+1)$, i.e.\ the Collatz block read modulo $m$. Note that $d_w$ itself is coprime to $6$: $d_w\mid G_w=|3^r-2^K|$, and $3^r-2^K$ is odd and not divisible by $3$.
\begin{proposition}[Divisor identity]\label{prop:C2id}
For any probability law $\Prob'$ on words of length $r$,
\[
\E'\log d_w=\sum_{m\ge5,\ (m,6)=1}\Lambda(m)\,\Prob'\big(F_w=\mathrm{id}\text{ on }\Z/m\Z\big),
\]
where $\Lambda$ is the von Mangoldt function ($\Lambda(p^k)=\log p$, and $0$ otherwise; see \citep{apostol}).
\end{proposition}
\begin{proof}
\emph{The mechanism.} The identity $\log n=\sum_{m\mid n}\Lambda(m)$ turns a logarithm of an integer into a sum over its prime-power divisors, so that the expectation of $\log d_w$ becomes a sum over moduli of the probabilities that $m$ divides $d_w$. (It is the Mellin-transform pair $-\zeta'/\zeta=\sum\Lambda(m)m^{-s}$ in disguise: $\zeta(s)\cdot(-\zeta'/\zeta)=-\zeta'$.)

\emph{Step 1.} For each word, $\log d_w=\sum_{m\mid d_w}\Lambda(m)$. Only $m$ coprime to $6$ contribute, since $d_w$ is. Taking $\E'$ and exchanging the finite sums gives $\E'\log d_w=\sum_m\Lambda(m)\Prob'(m\mid d_w)$.

\emph{Step 2 ($m\mid d_w\iff F_w=\mathrm{id}$).} For $m$ coprime to $6$: $m\mid d_w\iff m\mid G_w\text{ and }m\mid C_w$. Now $F_w(x)-x=2^{-K}\big((3^r-2^K)x+C_w\big)$ in $\Z/m$. If $m\mid G_w$ and $m\mid C_w$ this vanishes for every $x$. Conversely, if it vanishes for all $x$, take $x=0$ to get $m\mid C_w$ and then $x=1$ to get $m\mid3^r-2^K=\pm G_w$.
\end{proof}
The Lean module \texttt{CollatzCritical/Divisor.lean} proves the finite-sum exchange of Step~1 for an arbitrary finite family of words, given the divisor-sum identity for $\log$ from Mathlib.

\noindent This is Part~I's cancellation-transport and modular-return mechanism (Theorems~12.1--12.2) read at the level of the ensemble: ``$m$ divides $d_w$'' means that the block is the \emph{identity} on $\Z/m$, i.e.\ it returns every residue class to itself. The multiplier of $F_w$ is $3^r2^{-K}\in(\Z/m)^\times$, and this gives an exact arithmetic obstruction, the selection rule below, which a uniform-mixing heuristic does not see.
\begin{proposition}[Selection rule]\label{prop:selection}
Let $m$ be coprime to $6$ and $\langle2\rangle_m\le(\Z/m)^\times$ the subgroup generated by $2$. If $m\mid d_w$ for a word $w$ of length $r$, then $3^r\in\langle2\rangle_m$. Consequently, if $3^r\notin\langle2\rangle_m$ then $\Prob'(m\mid d_w)=0$ for \emph{every} law $\Prob'$ on words of length $r$.
\end{proposition}
\begin{proof}
$m\mid d_w$ implies $m\mid G_w$, i.e.\ $3^r\equiv2^K\pmod m$, and $2^K\in\langle2\rangle_m$.
\end{proof}
\begin{example}[The prime $7$, worked out]\label{ex:mod7}
The powers of $2$ modulo $7$ are $1,2,4,1,2,4,\dots$, so $\langle2\rangle_7=\{1,2,4\}$. The powers of $3$ modulo $7$ are
\[
\begin{array}{c|cccccccc}
r&1&2&3&4&5&6&7&8\\\hline
3^r\bmod7&3&2&6&4&5&1&3&2
\end{array}
\]
(period $6$; $3$ is a primitive root mod $7$). For odd $r$ the residues are $\{3,6,5\}$, disjoint from $\{1,2,4\}$; for even $r$ they are $\{2,4,1\}=\langle2\rangle_7$. Hence \emph{$7\nmid 3^r-2^K$ for every odd $r$ and every $K$}: whenever the length of the word is odd, $d_w$ is never divisible by $7$, whatever the valuations. The same holds for $m=17$ and $m=49$, and for every $m$ with $3^r\notin\langle2\rangle_m$ for the given $r$. The density of $r$ for which the rule permits $m\mid d_w$ is $|\langle2\rangle_m|/|\langle2,3\rangle_m|$. Thus $\E\log d_w$ is modulated by arithmetic periodicities in $r$. The uniform-mixing value obtained by averaging over $\langle2,3\rangle_m$ (which gives $\E\log d_w\approx0.243$ from prime powers $m\le20000$) is the average of this modulation over $r$, and the values at fixed $r$ differ from it according to the parity of $r$ (Table~\ref{tab:mod}). The Lean module \texttt{CollatzCritical/Selection.lean} proves the case $m=7$.
\end{example}
\paragraph{Exact modular dynamic programme.} The affine state is an \emph{exact} Markov augmentation of the flow: adjoin $C_j\bmod m$ to $(H_j,K_j)$ with the update $C_{j+1}=3C_j+2^{K_j}$. For fixed $m$ the survivor law of $(K_r,C_r\bmod m)$ can be computed exactly by dynamic programming over $(K,c)$ (a one-pole filter in $K$), and $\Prob_{\mu_r}(m\mid d_w)=\sum_{K:\,3^r\equiv2^K\ (m)}\Prob(K_r=K,\,C_r\equiv0)/Z_r$. Table~\ref{tab:mod} gives the results, which confirm the selection rule exactly (the zeros are exact zeros, not small numbers).
\begin{table}[ht]
\centering\small
\begin{tabular}{rcccccc}
$r$ & 100 & 101 & 102 & 103 & 200 & 201\\ \hline
$m=5$ & 0.0511 & 0.0519 & 0.0435 & 0.0509 & 0.0541 & 0.0452\\
$m=7$ & 0.0478 & 0 & 0.0443 & 0 & 0.0504 & 0\\
$m=17$ & 0.0067 & 0 & 0.0077 & 0 & 0.0085 & 0\\
$m=49$ & 0.0003 & 0 & 0.0028 & 0 & 0.0025 & 0\\ \hline
$\sum_{m\le100}\Lambda(m)\Prob(m\mid d_w)$ & 0.256 & 0.155 & & & 0.307 & 0.157
\end{tabular}
\caption{Exact $\Prob_{\mu_r}(m\mid d_w)$ for selected prime powers $m$, and the partial sum of $\E_{\mu_r}\log d_w$ over all prime powers $m\le100$ coprime to $6$.}\label{tab:mod}
\end{table}
The partial sums show that the contribution of small moduli alone is $\approx0.26$--$0.31$ for even $r$ and $\approx0.16$ for odd $r$. They are consistent with the Monte Carlo means of Table~\ref{tab:n6} ($0.31$--$0.32$ at $r=100,200$; $0.16$ at $r=25$), which include all moduli.
\begin{conjecture}[Tightness of the common divisor]\label{conj:C2}
$\sup_r\E_{\mu_r}\log d_w<\infty$, and $\log d_w$ is tight under $\nu$. Moreover $\mu_r(\log d_w\ge\varepsilon r)\le e^{-c(\varepsilon)r}$.
\end{conjecture}
The last statement is expected to follow from the sector counts of \citep{paper1} (Theorem~5.3: the weights of sectors $D\le e^{(g-\varepsilon)r}$ are exponentially suppressed relative to $\rho^r$). The first two statements involve uniform estimates over moduli up to $e^{cr}$ rather than fixed-modulus mixing: a spectral gap of the affine walk on $\mathrm{Aff}(\Z/m)$ of size $\gtrsim1/\log m$, together with control of the selection-rule phase, which is an input of sum--product type.
\begin{table}[ht]
\centering\small
\begin{tabular}{rrrrrr}
$r$ & 25 & 50 & 100 & 200 & 400\\ \hline
$\E^*\log d$ (survivors) & 0.164 & 0.315 & 0.307 & 0.320 & 0.323\\
$\E_{\mu_r}\log d$ & 0.182 & 0.308 & 0.263 & 0.323 & 0.358\\
median & 0 & 0 & 0 & 0 & 0\\
90th percentile & 0 & $\log5$ & $\log5$ & $\log5$ & $\log5$\\
99th percentile & 3.22 & 4.34 & 4.21 & 4.44 & 4.44
\end{tabular}
\caption{Monte Carlo: $60\,000$ survivor words per length drawn from $\Ps$ by rejection, $d_w=\gcd(G_w,C_w)$ computed in exact integer arithmetic; the second row reweights by $e^{-\theta_*H_r}$ to obtain $\mu_r$ (noisier). Rare words with $D_w=1$ (so $d_w=G_w$) produce the maxima (e.g.\ $\log d=27.5$ at $r=25$) and are the $D=1$ sector of \citep{paper1}.}\label{tab:n6}
\end{table}
Table~\ref{tab:n6} supports Conjecture~\ref{conj:C2}. The augmented chain $(H_j,K_j,C_j\bmod m)$ is the natural arena for a renormalization treatment that keeps the selection rules instead of averaging them away, simultaneously for several moduli $m$ (Section~\ref{sec:discussion}).

%% file: sections/s10_integers.tex
\section{Transfer to the integers}\label{sec:integers}
\noindent\textbf{Overview.} The results of Sections~\ref{sec:flow}--\ref{sec:stability} describe the survivor ensemble, that is, independent Haar-random $2$-adic starting values. The positive integers $1,3,5,\dots$ enter through the coefficient stopping time $\sg(n)$. This section (i) formulates a quantitative statement on coefficient stopping times, $\mathrm S(A)$ below, and shows that it controls the convergence of every orbit through explicit thresholds (Proposition~\ref{prop:reduction}); (ii) proves the ensemble version of that statement with the explicit constant $1/|F(1)|$ (Proposition~\ref{prop:BC}); and (iii) compares the scales on which the ensemble and the integers are related by the transfer theorem of Part~I, and computes the extinction scale of the survivor density. The reduction is in the spirit of Terras \citep{terras} and Everett \citep{everett}, and the explicit guard thresholds are those of Part~I.

\noindent\textbf{A worked example.} For $n=7$ the heights are those of Table~\ref{tab:running}: $H_1,H_2,H_3>0$ and $H_4<0$, so $\sg(7)=4$ and $T^4(7)=5<7$. The coefficient bound used below is, for $j=4$, $C_4=73\le4\cdot3^3=108$, and the guard threshold is $U^*_4=\max_{j\le4}\frac{j3^{j-1}}{2^{b_j}-3^j}=\max\{1,\tfrac67,\tfrac{27}5,\tfrac{108}{47}\}=\tfrac{27}5=5.4$ (with $b_j=2,4,5,7$). Since $7>5.4$, Lemma~\ref{lem:guard} below predicts that the orbit of $7$ has descended below $7$ at its first failure, as it has. The reduction of this section is the statement that, once the threshold is exceeded, this behavior is automatic and the only remaining question is how long the first failure can be postponed.

\subsection{A reduction}
For odd $n$ let $T$ be the accelerated odd-to-odd map, $\sg(n)=\min\{j\ge1:H_j(n)<0\}\in\N\cup\{\infty\}$ the \emph{coefficient stopping time} (first time the coefficient $3^j/2^{K_j}$ of the affine block drops below $1$), and put $b_j=\min\{b:2^b>3^j\}=\lfloor j\kappa\rfloor+1$. The \emph{first-failure guard} of Part~I is
\[
U_r^*=\max_{1\le j\le r}\frac{j\,3^{j-1}}{2^{b_j}-3^j},
\]
nondecreasing in $r$ and, by the logarithmic-form gap, at most polynomial in $r$ \citep{paper1}. The following lemma explains where it comes from.
\begin{lemma}[First failure forces descent]\label{lem:guard}
Let $n$ be odd and $j=\sg(n)<\infty$. If $n>U^*_j$, then $T^j(n)<n$.
\end{lemma}
\begin{proof}
Write $x_j=T^j(n)=(3^jn+C_j)/2^{K_j}$ (Section~\ref{sec:denominator}). Because $j$ is the \emph{first} failure, $H_i\ge0$ for $i<j$, i.e.\ $2^{K_{i}}\le3^{i}$ for $i<j$. Then
\[
C_j=\sum_{i=1}^j3^{j-i}2^{K_{i-1}}\le\sum_{i=1}^j3^{j-i}3^{i-1}=j\,3^{j-1}.
\]
At the failure, $2^{K_j}>3^j$, so $K_j\ge b_j$ and $2^{K_j}-3^j\ge2^{b_j}-3^j>0$. Now $x_j<n$ is equivalent to $3^jn+C_j<2^{K_j}n$, i.e.\ $C_j<(2^{K_j}-3^j)n$, and this holds because $C_j\le j3^{j-1}=\frac{j3^{j-1}}{2^{b_j}-3^j}(2^{b_j}-3^j)\le U^*_j(2^{K_j}-3^j)<n(2^{K_j}-3^j)$.
\end{proof}
\begin{definition}[Statement $\mathrm S(A)$]\label{def:SA}
$\sg(n)\le A\ln n$ for all odd $n>n_0$.
\end{definition}
\begin{proposition}[Reduction to a logarithmic stopping-time bound]\label{prop:reduction}
Suppose $\mathrm S(A)$ holds, and let $N\ge n_0$ be such that $n>U^*_{\lfloor A\ln n\rfloor}$ for all odd $n>N$. If every odd $n\le N$ reaches $1$ under $T$, then every positive integer reaches $1$ under the Collatz map.
\end{proposition}
\begin{proof}
Strong induction on odd $n$. Let $n>N$ be odd and $j=\sg(n)$. By $\mathrm S(A)$, $j\le r:=\lfloor A\ln n\rfloor$, and since $U^*$ is nondecreasing, $n>U^*_r\ge U^*_j$. By Lemma~\ref{lem:guard}, $T^j(n)<n$. Now $T^j(n)$ is an odd positive integer smaller than $n$, so it reaches $1$ by the induction hypothesis (or by the finite verification, if it is $\le N$); hence so does $n$. Even integers reach an odd integer after finitely many halvings.
\end{proof}
The Lean module \texttt{CollatzCritical/Reduction.lean} proves the abstract induction (for any map $T$, any property ``Reach'' closed under pull-back along iterates, and any descent hypothesis for $n>N$); the Collatz-specific parts (Lemma~\ref{lem:guard} and the statement $\mathrm S(A)$) are treated in the text, and would enter a Lean formalization as hypotheses.
\begin{remark}[Explicit thresholds]\label{rem:thresholds}
We computed $U_r^*$ exactly (rational arithmetic) for $r\le3000$: $U^*_r=1.19\times10^3,\,3.33\times10^3,\,1.28\times10^4,\,2.71\times10^4,\,9.97\times10^4,\,3.31\times10^5,\,1.17\times10^6$ at $r=50,100,200,300,500,1000,3000$. The largest $r$ with $e^{r/A}\le U^*_r$ is $r=121,160,176,255$ for $A=15,18.2,20,25$, so the hypothesis on $N$ holds with $N\approx3.3\times10^3,\ 6.7\times10^3,\ 6.7\times10^3,\ 2.7\times10^4$ for all $n<e^{3000/A}$ (between $10^{52}$ and $10^{87}$); beyond that range the hypothesis on $N$ is governed by explicit constants in the polynomial bound for $U^*_r$. The finite verification is covered by the computations of \citep{barina,barina25}, which reach all $n<2^{71}$, so that the substantive hypothesis in Proposition~\ref{prop:reduction} is the logarithmic bound $\mathrm S(A)$ itself. Empirically (Table~\ref{tab:records}) the best constant is $A\approx13.19$ for $n<2^{32}$.
\end{remark}

\subsection{The model statement}
\noindent In the model in which the starting values are replaced by independent Haar-random $2$-adic integers $\xi_1,\xi_2,\dots$, the coefficient stopping time satisfies $\Prob(\sg(\xi)>r)=Z_r(1,0)$ \emph{exactly} (Proposition~\ref{prop:dict}), and Proposition~\ref{prop:tilt} gives a rigorous tail bound.
\begin{proposition}[Model Borel--Cantelli]\label{prop:BC}
For every $A>1/|F(1)|\approx18.19$, almost surely $\sg(\xi_k)\le A\ln k$ for all but finitely many $k$.
\end{proposition}
\begin{proof}
For a real $t>0$, $\Prob(\sg>t)=\Prob(\sg>\lfloor t\rfloor)=Z_{\lfloor t\rfloor}\le\rho^{\lfloor t\rfloor}\le\rho^{t-1}$ since $\rho<1$ and $\lfloor t\rfloor>t-1$. With $t=A\ln k$, $\rho^{A\ln k}=k^{A\ln\rho}=k^{-A|F(1)|}$ (as $\ln\rho=F(1)<0$). So $\Prob(\sg(\xi_k)>A\ln k)\le\rho^{-1}k^{-A|F(1)|}$, which is summable exactly when $A|F(1)|>1$. The first Borel--Cantelli lemma gives the claim.
\end{proof}
\subsection{Ensemble and integer scales}
Statement $\mathrm S(A)$ concerns the deterministic sequence $n=1,3,5,\dots$, whereas Proposition~\ref{prop:BC} concerns independent Haar-random starts. The two are related by the transfer theorem of Part~I: for $r\le\log_3M$ the density of $\{n\le M:\sg(n)>r\}$ equals $Z_r(1,0)$ up to relative error $3^r/M$. The transfer window is therefore $r<\log_3M=0.91\ln M$, while the first-moment argument of Proposition~\ref{prop:BC} operates at $r=A\ln M$ with $A>18.19$; the two scales differ by a factor of about $20$. For $r>\log_3M$ the survivor cylinders have modulus about $3^r>M$, so each cylinder class contains at most one integer of $[1,M]$, and the survivor count in $[1,M]$ is the number of survivor words $w$ whose least positive representative $\beta_w$ satisfies $\beta_w\le M$. Equidistribution of the representatives $\beta_w$ out to $r\gg\ln M$ is thus the statement that carries the exact ensemble results of Sections~\ref{sec:flow}--\ref{sec:critical} to integer starting values on the scale of Proposition~\ref{prop:BC}. Table~\ref{tab:sieve} shows that the ensemble prediction holds to within $0.6\%$ up to $r\approx6.4\ln M$, well beyond the transfer window, which makes this equidistribution a quantitative question that can be studied numerically and analytically; it is one of the directions listed in Section~\ref{sec:discussion}.

\subsection{Extinction scale}
The expected number of integers $n\le M$ with $\sg(n)>r$ is $M\,Z_r(1,0)$. By Theorem~\ref{thm:prefactor} this is $\approx M\rho^rr^{-3/2}\Phi$, which drops below $1$ at the \emph{extinction scale} $r_{\mathrm{ext}}(M)$ defined by $\rho^rr^{-3/2}\cdot10.65\,M=1$. At $M=2^{34}$ this is $r_{\mathrm{ext}}\approx316$ ($r_{\mathrm{ext}}/\ln M\approx13.4$), against the observed maximum $\sg=345$ at $2^{34}$ (the sieve data show an excess of survivors over the ensemble beyond $r\approx200$). Asymptotically $r_{\mathrm{ext}}\sim\ln M/|F(1)|=18.19\ln M$. The polynomial correction $r^{-3/2}$ makes the approach slow, so that $18.19$ is a limiting constant and the ratio $r_{\mathrm{ext}}/\ln M$ at accessible $M$ is smaller ($13.4$ at $M=2^{34}$).

%% file: sections/s11_discussion.tex
\section{Discussion and outlook}\label{sec:discussion}
\paragraph{Summary of the picture.} The survivor ensemble at $(\beta,t)=(1,0)$ is a centered random walk with a hard wall, and the formalism of Part~I supplies its arithmetic dressing. The exact flow and Markov structure (Section~\ref{sec:flow}), the envelope $\rho^r$ and the sharp oscillating prefactor with its dense discontinuities (Sections~\ref{sec:tilt}--\ref{sec:SA}), and the infinite-volume state as a Bessel-$3$ Doob transform under the ratio limit (Section~\ref{sec:critical}) form a complete description of the free energy, the finite-size structure and the state. The numerical tests of Section~\ref{sec:numerics} show that the same description accounts for the integer survivor densities well beyond the proved transfer window. The arithmetic enters only through the translation term, which is irrelevant, and through $\log d_w$, which is constrained by exact selection rules (Sections~\ref{sec:denominator}--\ref{sec:stability}).

\paragraph{Place in the statistical mechanics of Collatz trajectories.} In the language of statistical mechanics, Part~I determined the pressure of the survivor ensemble and its two-branch structure, and the present paper determines the corresponding critical state and its finite-size scaling: the boundary exponent $3/2$, the quasi-periodic phase $\{r\kappa\}$, and the $\sqrt j$ scale of the conditioned heights, with $H_j$ growing like $\sqrt j$ so that the escape observable satisfies $E_r/r\to0$ at the marginal level (Corollary~\ref{cor:marginal}). The critical state is compatible with the divergence condition of Part~I (Remark~\ref{rem:tautology}), and the description is formulated for the ensemble of independent Haar-random starts. For the integers themselves, Part~I (Section~13.2) shows that no stationary probability exists, so that statements about a fixed integer are statements about its deterministic digit sequence; Section~\ref{sec:integers} identifies the scale on which the ensemble and the integers are compared, and the numerical sieve shows how far the ensemble description extends on that scale.

\paragraph{Directions.} The results suggest the following programme.
\begin{enumerate}
\item \emph{Ratio limit.} Establish Hypothesis~\ref{hyp:RL} directly, using the explicit harmonic function $V$ and the Sparre Andersen/Wiener--Hopf factorization, so that the critical state is obtained without reference to a local limit theorem for killed walks.
\item \emph{Joint large-deviation spectrum.} Extend Section~\ref{sec:SA} from $(\beta,t)=(1,0)$ to the $t\ne0$ tilt of Part~I, where $\log D_w$ is no longer additive. The exact formula \eqref{eq:Er} suggests a two-variable generating function in $(H_r,\log d_w)$ whose singularities would give the full phase diagram at the level of the prefactor.
\item \emph{Mixed-modulus renormalization.} Carry the augmented chain $(H_j,K_j,C_j\bmod m)$ through the exact flow for several moduli simultaneously, preserving the selection rule of Proposition~\ref{prop:selection} instead of averaging it, and use the identity of Proposition~\ref{prop:C2id} to study Conjecture~\ref{conj:C2}.
\item \emph{Survivor excess.} Explain the excess of integer survivors over $Z_r(1,0)$ at $r\gtrsim200$ for $M=2^{34}$; a cluster structure of survivor integers inside preimage trees \citep{applegatetrees} is a natural candidate and is testable at smaller $M$.
\item \emph{Equidistribution of survivor representatives.} Quantify the equidistribution of the least positive representatives $\beta_w$ of survivor classes beyond the Haar window, for instance by Fourier analysis of the cylinder classes; this is the quantitative form of the comparison of scales in Section~\ref{sec:integers}.
\end{enumerate}

%% file: sections/s12_appendix.tex
\appendix
\section{Numerical methods and code}\label{app:code}
Everything below is in the directory \texttt{code/} of the repository, and \texttt{scripts/run\_all.sh} runs it in the right order. The default run uses the shipped sieve data \texttt{data/sieve\_34.csv} and takes a few minutes; \texttt{scripts/run\_all.sh --full} also recompiles and reruns the sieve to $2^{34}$ (a few minutes on two cores) and the Monte Carlo and modular programmes.
\begin{itemize}
\item \texttt{sieve.cpp}, \texttt{gen\_bj.py}: Multithreaded C++ sieve for $\sg(n)$ on the first $M=2^L$ odd integers with exact $128$-bit arithmetic; fails at step $j$ iff $K_j\ge b_j=\lfloor j\kappa\rfloor+1$ (thresholds stored in \texttt{bj.h}). Output: CSV \texttt{L,r,count}.
\item \texttt{analyze.py}: exact $Z_r(1,0)$ by the $(j,K)$ recursion and the comparison of Table~\ref{tab:sieve}.
\item \texttt{records.cpp}: records of $\sg(n)$ and $\sg(n)/\ln n$ (Table~\ref{tab:records}).
\item \texttt{sparre\_andersen.py}: the recursion \eqref{eq:Zrecursion}, Lemma~\ref{lem:cr}, the prefactor $\Phi$ of \eqref{eq:Phi}, jump sizes and the constants of Corollary~\ref{cor:prefactor}; writes \texttt{b\_sa.npy}.
\item \texttt{figs.py}: Figures~\ref{fig:prefactor}--\ref{fig:sieve} (it reads \texttt{b\_sa.npy} and therefore runs after \texttt{sparre\allowbreak\_andersen.py}).
\item \texttt{guard\_check.py}: exact $U_r^*$ and the crossing check of Remark~\ref{rem:thresholds}.
\item \texttt{n6\_dtail.py}, \texttt{n6\_pred.py}, \texttt{n6\_modular.py}: Table~\ref{tab:n6}, the uniform-mixing comparison value, and the exact modular dynamic programmes of Table~\ref{tab:mod}.
\item \texttt{n1\_survival.py}, \texttt{n2\_bessel.py}, \texttt{n2\_bessel\_check.py}: Table~\ref{tab:n1}, the conditioned moments, and the horizon/clipping error control of Table~\ref{tab:n2}.
\end{itemize}
The survival recursion is $f_{j+1}=\mathrm{lfilter}([0,\tfrac12],[1,-\tfrac12],f_j)$ on the $K$-axis truncated at $\lfloor(j+1)\kappa\rfloor$ (the one-pole filter implements $\sum_{a\ge1}2^{-a}f_j(K-a)$). The conditioned kernel \eqref{eq:kernel} uses the backward recursion started at the wall, with normalization by the value at the wall and clipping at $10^{250}$ to avoid underflow.

\section{Lean 4 formalization}\label{app:lean}
The formalization policy of Part~I is followed: external classical inputs enter as explicit hypotheses, never as axioms, and there is no \texttt{sorry}. The Lean sources (library \texttt{CollatzCritical}, in the style of the companion repository \citep{paper1lean}, written for Lean~4 \citep{lean4} and Mathlib \citep{mathlib}) build with Lean v4.34.0 and the Mathlib revision of Part~I: all modules and the executable checks pass, and the declarations depend only on \texttt{propext}, \texttt{Classical.choice} and \texttt{Quot.sound} (build report \texttt{LEAN\_BUILD\_REPORT.txt} in the repository). Modules:
\begin{itemize}
\item \texttt{Displacement}: Steps 3--4 of Theorem~\ref{thm:B2} (divisibility of the displacement; an odd divisor of an even number is at most half of it).
\item \texttt{GapIdentity}: Proposition~\ref{prop:B1} and the algebra of Step~5 of Theorem~\ref{thm:B2}.
\item \texttt{Tilt}: the identity $\rho=(\kappa-1)e^{\theta_*g}=e^{s(\kappa)-g}$ of Proposition~\ref{prop:tilt}(2), with $\theta_*$ defined by $2^{1+\theta_*}=\kappa/(\kappa-1)$, and the normalization of the tilted geometric law.
\item \texttt{Selection}: the modulus $7$ case of Proposition~\ref{prop:selection} (Example~\ref{ex:mod7}).
\item \texttt{Divisor}: the finite-sum exchange behind Proposition~\ref{prop:C2id}, using Mathlib's von Mangoldt identity.
\item \texttt{Survivors}: the recursion \eqref{eq:flow} over $\mathbb Q$ with an integer-only survival test, nonnegativity of $U_n$; and, in \texttt{CollatzCriticalTests}, checks of $Z_0,\dots,Z_8$ and of \eqref{eq:Zrecursion} for $r\le8$.
\item \texttt{Reduction}: the abstract descent induction behind Proposition~\ref{prop:reduction}.
\end{itemize}
\emph{Scope.} The formalization covers the algebraic and finite components listed above. The classical inputs (the Sparre Andersen identity, local limit theorems, the invariance principle for conditioned walks, and the facts on Bessel processes), Hypothesis~\ref{hyp:RL}, and Lemma~\ref{lem:guard} with the guard inequality are stated and proved or cited in the text; in Lean they would enter as hypothesis structures, following the policy of Part~I.